\documentclass[BCOR=12mm, DIV=default,twoside, pagesize, draft]{scrartcl}

\addtokomafont{caption}{\small}
\setkomafont{captionlabel}{\sffamily\bfseries}

\usepackage[final]{graphicx}
\usepackage{tikz}    
\usetikzlibrary{arrows,automata} 
\usepackage{array}
\usepackage{todonotes}
\usepackage{amsmath, amssymb, amsthm} 
\usepackage[utf8x]{inputenc}
\usepackage{libertine} 
\usepackage[T1]{fontenc}
\usepackage[english]{babel}
\usepackage{url}
\usepackage{float}
\usepackage{hyperref}
\usepackage{float}

\usepackage{faktor,csquotes,color}
\usepackage{pgfplots} 
\usepackage{enumitem}
\usepackage{stackengine}
\usepackage{breqn}
\usepackage{diagbox}

\usepackage{float} 
\usetikzlibrary{arrows}
\usetikzlibrary{datavisualization.formats.functions}
\pgfplotsset{compat=1.12}
\usepgfplotslibrary{fillbetween}
\usetikzlibrary{patterns}
	
\usepackage{accents}
\usepackage{bbm}

\usepackage{dsfont}

\usepackage{changes}

\newcommand{\stkout}[1]{\ifmmode\text{\sout{\ensuremath{#1}}}\else\sout{#1}\fi}
\setdeletedmarkup{\stkout{#1}}

\usepackage{units,varioref}

\usepackage[shortcuts]{extdash}

\usepackage{scrlayer-scrpage}
\KOMAoptions{draft=false}

\usepackage{mathtools}
\mathtoolsset{showonlyrefs,showmanualtags}
\numberwithin{equation}{section}

\allowdisplaybreaks 
\clearpairofpagestyles
\automark[section]{section}
\ohead{\headmark}
\ofoot[\pagemark]{\pagemark}

\newtheoremstyle{break}{\topsep}{\topsep}{\itshape}{}{\bfseries}{.}{\newline}{}
\newtheoremstyle{exampl}{\topsep}{\topsep}{\upshape}{}{\bfseries}{.}{\newline}{}

\theoremstyle{plain}
\newtheorem{theorem}{Theorem}[section]
\newtheorem{lem}[theorem]{Lemma}  
\newtheorem{proposition}[theorem]{Proposition}  
\newtheorem{cor}[theorem]{Corollary}

\theoremstyle{definition}

\newtheorem*{ai}{Declaration on use of AI}

\theoremstyle{remark}
\newtheorem{rem}[theorem]{Remark}

\def\F{\mathcal F}

\def\E{\mathbb E}

\title{The Brownian scanning problem\\over a fixed horizon}

\author{Henri Doerks, Erik Ekström
and Topias Tolonen-Weckström \\ {\small \textit{Department of Mathematics, Uppsala University, Sweden}}\thanks{Author e-mail addresses: \href{mailto: henri.doerks@math.uu.se}{henri.doerks@math.uu.se}, \href{mailto: ekstrom@math.uu.se}{ekstrom@math.uu.se}, and \href{mailto: topias.tolonen@math.uu.se}{topias.tolonen@math.uu.se}.}}

\date{\today}

\begin{document}
	\maketitle

	\begin{abstract} 
We study a scanning problem, where a multi-dimensional Brownian motion is given, with exactly one drifting coordinate. 
In a setting with a fixed total observation time, the question is how to distribute the available observation time between the coordinates in order to find the drifting coordinate with the highest possible probability.
Adopting a Bayesian approach, we establish optimality of both the Follow-the-Leader and Follow-the-Runner-Up strategies. We also make comparisons of the optimal value with the value of some other natural strategies.
	\end{abstract}
	
	\vspace{1mm}
	
	
\section{Introduction} \label{sec:intro}

Consider a situation where three coins are given, two of which are "unbiased" whereas one is "biased" and gives consistently too high a proportion of heads. 
To determine which coin is biased, the coins can be tossed one at a time, and a strategy is a rule that decides which coin to toss next, based on the outcomes observed so far.
In the {\bfseries optimal scanning problem}, one looks for a strategy that maximizes the probability of finding the biased coin.
A classical strategy for this kind of problems is the so-called Follow-the-Leader (FTL) strategy, in which one consistently chooses the coin that has the largest (conditional) probability of being the biased one. 

While the overall aim in a scanning problem is to maximize statistical precision and, possibly at the same time, minimize the cost of experiments, 
different problem formulations can be used to make this precise. For instance, in the coin example above, one can look for a strategy that
\begin{itemize}
    \item [(A)]
    minimizes the expected cost of experiments given a pre-specified precision (fixed confidence);
    \item [(B)]
    maximizes precision among those allowing for a pre-specified number of coin tosses (fixed time); 
    \item[(C)]
    minimizes a linear combination of expected precision and cost of experiments.
\end{itemize}

We study a continuous-time version of the above situation, in which exactly one, a priori unknown, coordinate of a multi-dimensional Brownian motion has a drift of known size. In order to find the drifting coordinate as efficiently as possible, the objective is to answer the question of how to distribute the total observation time between coordinates.
This problem was introduced and independently studied in \cite{PR} and \cite{zigangirov}, both using 
criterion (A) above. More precisely, the scanning is 
continued until
the first time that the largest coordinate of the posterior probability process is above a given precision level, and then the strategy that minimizes the total expected scanning time is sought. 
It is claimed in \cite{PR}, but without proof, that FTL is always an optimal strategy when criterion (A) is used. A similar assertion is made in \cite{zigangirov} for the uniform starting point and in \cite{KY} for a general initial prior, but with unsatisfactory proofs. In fact, 
a more recent reference \cite{ERZ} shows that FTL is {\bfseries not} always optimal: there are initial prior distributions for which the performance of FTL is strictly suboptimal. 

Naturally, the optimality of a strategy may depend on the specific criterion imposed. 
In the current article, we use the continuous-time analogue of criterion (B), 
i.e. we allow for a pre-determined total observation time $T$ to be distributed dynamically between the different coordinates of the Brownian motion, and we look for a strategy that maximizes the probability of detecting the drifting coordinate. 

To do that, we first carefully construct a boundary value problem from which we obtain a candidate value function corresponding to the FTL strategy.
A key to this construction is that, after a suitable change of measure, the dynamics of the posterior probability ratio process under FTL become particularly simple when one restricts the coordinates to be ordered by their respective ranks. 
We further find a symmetry in the value function of FTL that allows us to formulate suitable boundary conditions. 
Solving this boundary value problem is rather intricate as it involves a multi-dimensional degenerate diffusion process with non-standard reflection along the phases of its state-space where the leading coordinate changes.
For this, we exploit
the notion of {\bfseries perturbed Brownian motion}, cf. \cite{PW}, in combination with Feller's elastic boundary condition. 
Since the diffusive coordinate in the FTL strategy is perturbed in only one direction, the degenerate diffusion process can be constructed explicitly from a given Brownian path, and we are thus
able to derive a candidate value function 
for the FTL strategy. Equipped with this explicit formula we are able to establish the optimality of FTL under criterion (B), which is in stark contrast with the negative result reported in \cite{ERZ} where FTL is not optimal.

Notably, the corresponding scheme for the Follow-the-Runner-Up (FTRU) strategy would be more involved since the diffusive coordinate is perturbed in both directions, and a tractable construction from a Brownian path seems not available. On the other hand, our explicit formula for the value function can be used to prove that also FTRU is optimal for criterion (B).

Finally, we emphasize that the discrete coin-tossing example only serves as an introduction to the scanning problem and is not treated in this article. 
Also, in the main part of the paper we restrict our attention to the case of a three-dimensional scanning problem, which is the lowest dimension in which the problem has not been solved. Extensions to higher dimensions are straightforward and reported at the end of the paper.

\subsection{Related work}

As discussed above, the scanning problem for Brownian motion was first introduced and studied in \cite{PR} and \cite{zigangirov}, and subsequently also in \cite{KY} and \cite{ERZ}. 
In \cite{PR}, \cite{zigangirov} and \cite{KY}, it is claimed (under various degree of generality) that FTL is an optimal strategy under criterion (A), whereas \cite{ERZ} provides evidence that this is actually \textbf{not} the case for all prior distributions. 
This negative result was also confirmed in the PhD thesis \cite{murtinu}.
The specification of an optimal strategy and the corresponding value for criterion (A), however, remain unknown.

The scanning problem resembles formulations arising in \textbf{sequential testing} of the drift of Brownian motion. 
In these problems, however, there is no control for which coordinate to observe, but all processes are observed at full speed (in the coin tossing example: all coins are tossed in each round).
The classical version with a one-dimensional Brownian motion and a two-point distribution for the drift is treated in \cite{shiry}; one may note that such a case is actually equivalent to a scanning problem for a two-dimensional Brownian motion.
Also, it turns out that the obtained solution solves the problem both for criterion (A) and for criterion (C). 
In three dimensions, the sequential testing problem of finding a drifting coordinate was treated in \cite{EPZ} using criterion (C).

The scanning problem is also related to \textbf{search problems}, but with the key difference that a search problem could contain several drifting coordinates
(in the coin tossing example: all coins are biased or unbiased independently of each other, and the objective is to find a biased one). 
In \cite{bayraktar2013}, a search problem with infinitely many coordinates is treated, and optimality of FTL is 
obtained under criterion (C). In contrast, \cite{Ke2019} studies a case with a finite number of coordinates, and the FTL strategy is then not optimal for (C).
Search problems are also close in spirit to many \textbf{multi-armed bandit} and \textbf{dynamic allocation problems}. For a dynamic allocation problem in continuous time, see \cite{Karatzas84}. 
A bandit problem particularly close to ours is \textbf{best arm identification}. Here the means of the arms are unknown and the aim is to find the best arm rather than just a good one. 
The best arm is sought either using a fixed confidence level similar to (A) in 
\cite{GK-BAI}, or using a fixed time budget as in criterion (B) in \cite{ABM-BAI}. This literature is mainly algorithmic and aims at strategies with (asymptotic) performance guarantees, whereas we determine exactly optimal strategies for the scanning problem in fixed time.

More generally, the scanning problem we consider is a stochastic control problem under incomplete information, where the choice of \textbf{control affects the learning rate}. For related literature, see, e.g.,
\cite{DS}, \cite{EKMT} and \cite{EMO}. One may note, however, that in this literature one typically controls the {\em size} of the signal-to-noise ratio, whereas the problem in the current paper is a problem of choosing the {\em direction} of learning.

\section{Problem formulation}\label{sec:setup}

In this section we provide a weak formulation of the scanning problem in three dimensions
based on changes of the probability measure and the Girsanov theorem. For this, let 
$(\Omega, \F, \mathbb P)$ be a probability space equipped with two filtrations $\mathbb F=(\mathcal F(t))_{0\leq t<\infty}$ and 
$\mathbb G=(\mathcal G(t))_{0\leq t<\infty}$ with $\mathcal F(t)\subseteq \mathcal G(t)$, and both of which satisfy 
the "usual conditions" of completeness and right-continuity. We assume that the probability space is rich enough to accommodate a 
3-dimensional $(\mathbb P/\mathbb F)$-Brownian motion $X$ and an independent random variable $\theta$, measurable with respect to $\mathcal G(0)$, and with values in $\{1,2,3\}$. We denote $\pi_i=\mathbb P(\theta=i)$, $i=1,2,3$, so that $\pi_1+\pi_2+\pi_3=1$.

Moreover, we denote by $\mathcal U$ the collection of three-dimensional $\mathbb F$-progressively measurable processes $u(t)=(u_1(t),u_2(t),u_3(t))$ such that $0\leq u_i(\cdot)\leq 1$, $i=1,2,3$ and $u^2_1(t)+u^2_2(t)+u^2_3(t)=1$; we refer to such processes as admissible controls.
Given an admissible control $u\in\mathcal U$, the processes
$t\mapsto \int_0^t u^2_i(s)\,ds,$
$i=1,2,3$, are increasing and satisfy 
\[\int_0^t u^2_1(s)\,ds+\int_0^t u^2_2(s)\,ds+\int_0^t u^2_3(s)\,ds=t.\]
Below, $\int_0^t u^2_i(s)\,ds$ measures the total observation time
of coordinate $i$ up to time $t$.
For each such given admissible $u\in\mathcal U$, 
and for a given horizon $T_0\in(0,\infty)$, we introduce a measure $\mathbb P^u$ on $(\Omega,\mathcal G(T_0))$ by 
\[\frac{d\mathbb P^u}{d\mathbb P}=\Lambda(T_0),\]
where
\[\Lambda(t):=\exp\left\{-\frac{1}{2}\sum_{i=1}^3\int_0^{t} 1_{\{\theta=i\}}u_i^2(s)\,ds
+ \sum_{i=1}^3 \int_0^t 1_{\{\theta=i\}}u_i(s)\,dX_i(s) \right\}.\]
The process $\Lambda(\cdot)$ is then a non-negative $(\mathbb P,\mathbb G)$-local martingale, and hence also a supermartingale.
Moreover, using independence of $X$ and $\theta$, one finds that 
$\E[\Lambda(T_0)]=1$, and therefore $\Lambda$ is a martingale, so the measure $\mathbb P^u$ is a probability measure on $(\Omega, \mathcal G_{T_0})$.

By the Girsanov theorem, the process $X(\cdot)=(X_1(\cdot),X_2(\cdot),X_3(\cdot))$ satisfies
\[X_i(t)=1_{\{\theta=i\}}\int_0^t u_i(s)\,ds + W_i^u(t),\]
where $W^u(\cdot)=(W^u_1(\cdot),W^u_2(\cdot),W^u_3(\cdot))$ 
is a standard 3-dimensional $(\mathbb P^u,\mathbb G)$-Brownian motion. In particular, the process $W^u(\cdot)$ is independent of $\mathcal G(0)$ under $\mathbb P^u$, so $\theta$ and $W^u(\cdot)$ are independent under $\mathbb P^u$, with 
$\mathbb P^u(\theta=i)=\pi_i$.

To define our scanning problem, we formulate a Bayesian decision problem with time horizon $T\leq T_0$ and with three hypotheses
\[
H_1: \theta =1, \quad H_2: \theta =2, \quad \text{ and } \quad H_3:\theta=3
\]
that we test against each other. In line with e.g.~\cite{shiry,ZS}, let $d=d(\omega)$ be an $\F(T)-$measurable random variable taking values in $\{1,2,3\}$, and denote $\mathcal D_T$ the collection of such random variables. The interpretation of $d$ is that it is a decision variable at $T$, and that $H_i$ is accepted on the event $\{d=i\}$.

Given a control $u\in\mathcal U$, we use the conditional probabilities 
\[\Pi_i^u(t):=\mathbb P^u(\theta=i\vert \mathcal F(t)),\]
$i=1,2,3$, and note that $\Pi_i^u(0)=\pi_i$ and $\Pi_1^u(t) + \Pi_2^u(t)+ \Pi_3^u(t)=1$.
By optimizing over controls $u\in \mathcal U$ and decision variables $d\in\mathcal D_T$, we arrive at the weak formulation 
\begin{equation}\label{weak}
 \sup_{(\Omega,\mathcal F, \mathbb F,\mathbb G,\mathbb P,X,\theta)}    \sup_{d\in\mathcal D_T,u\in\mathcal  U}\mathbb P^u(d=\theta)
 \end{equation}
of our scanning problem. 

\begin{rem}\label{rem:weak}
   In the weak formulation \eqref{weak}, we optimize not only over controls $u$ and decision variables $d$, but also over the probabilistic set-up. For ease of notation, however, we will not write this out in full, but we rather simply write 
   \[
   \sup_{d\in\mathcal D_T,u\in\mathcal  U}\mathbb P^u(d=\theta)
 \]
 for the expression in \eqref{weak}.
\end{rem}
   
Using conditioning, for a fixed control $u\in\mathcal U$, we find that the decision 
\[d^u_T=\left\{\begin{array}{ll}
1 & \mbox{if }\Pi^u_1(T)\geq \max\{\Pi^u_2(T), \Pi^u_3(T)\}\\
2& \mbox{if }\Pi^u_2(T)\geq \Pi^u_3(T)\mbox{ and }\Pi^u_2(T)> \Pi^u_1(T)\\
3 & \mbox{if }\Pi^u_3(T)>\max\{\Pi^u_1(T), \Pi^u_2(T)\}\end{array}\right.\]
is optimal, and we have    
   \[\sup_{d\in\mathcal D_T,u\in\mathcal  U}\mathbb P^u(d=\theta)
    = \sup_{u\in\mathcal  U}\E^u\left[\max\left\{\Pi_1^u(T),\Pi_2^u(T),\Pi_3^u(T)\right\}\right],
\]
where $\mathbb E^u$ denotes the expected value with respect to $\mathbb P^u$.
The scanning problem with a fixed time $T\in[0,T_0]$ is thus equivalently specified as
\begin{equation}\label{eq:orginal_problem}
P (T,\pi_1,\pi_2,\pi_3):=   \sup_{u\in\mathcal U}\mathbb E^u[\max\{\Pi^u_1(T),\Pi^u_2(T),\Pi^u_3(T)\}],
    \end{equation}
and we aim at finding both the optimal value $P(T,\pi_1,\pi_2,\pi_3)$ as well as an optimal control $u\in\mathcal U$.

\section{A measure change}
\label{sec:filtering}
Following an idea from \cite{K}, we perform another change of measure that leads to a reformulation of the problem in terms of the posterior probability ratio process and an important simplification of its dynamics. 
We refer to \cite[Section 4]{EPZ} for further details of this measure change in a setting similar to ours.

For a given control process $u\in \mathcal U$, we introduce the posterior probability ratio processes 
\[\Phi^u_i(t):=\Pi^u_i(t)/\Pi^u_3(t),\] 
$i=1,2,3$, and note that 
\[\Pi^u_i(t)=\frac{\Phi_i^u(t)}{\Phi_1^u(t)+\Phi_2^u(t) +1}.\]

Now we define the measure $\mathbb Q^u(\cdot):=\mathbb P^u(\cdot\vert\theta=3)$. 
Then $\mathbb Q^u\ll\mathbb P^u$, and
\[\E^u\left[\Pi_3^u(T)1_A\right] = \E^u\left[1_{\{\theta=3\}}1_A\right]
=\pi_3\mathbb Q^u(A)\]
for $A\in\mathcal F(T)$,
which shows that 
\[\frac{d\mathbb Q^u_T}{d\mathbb P^u_T} = \frac{\Pi_3^u(T)}{\pi_3}=\frac{1+\phi_1+\phi_2}{1+\Phi^u_1(T)+\Phi_2^u(T)},\]
where $\mathbb P^u_T$ and $\mathbb Q^u_T$ denote the restrictions of 
$\mathbb P^u$ and $\mathbb Q^u$ to $\mathcal F(T)$, respectively.
Consequently,
\begin{equation}\label{eq}
\mathbb E^u[\max\{\Pi^u_1(T),\Pi^u_2(T),\Pi^u_3(T)\}] = \frac{1}{1+\phi_1+\phi_2}\mathbb E^{\mathbb Q^u}[\max\{\Phi^u_1(T),\Phi^u_2(T),1\}]
\end{equation}
for any fixed strategy $u\in\mathcal U$.

Now, for $T\in[0,T_0]$, we define the function 
\begin{equation}\label{eq:value_function}
V(T,\phi_1,\phi_2):=\sup_{u\in\mathcal U}\mathbb E^{\mathbb Q^u}[\max\{\Phi^u_1(T),\Phi^u_2(T),1\}].
\end{equation}
By \eqref{eq}, the optimization problems \eqref{eq:orginal_problem} and \eqref{eq:value_function} are equivalent in the sense that an optimizer $u\in\mathcal U$ in \eqref{eq:value_function} is also an optimizer in \eqref{eq:orginal_problem}, and vice versa. In particular, and since $\pi_3=(1+\phi_1+\phi_2)^{-1}$,
\[P(T,\pi_1,\pi_2,\pi_3)=\pi_3 V\left(T,\frac{\pi_1}{\pi_3},\frac{\pi_2}{\pi_3}\right)=\pi_3V\left(T,\phi_1,\phi_2\right).\]

The introduction of $\mathbb Q^u$ and the reformulation of the problem above are motivated by the resulting dynamics of $\Phi^u$.
At first, it can be shown that 
\begin{equation}\label{eq:PhiY}
\Phi_i^u(t)=e^{Y_i^u(t)-Y_3^u(t)},
\end{equation}
where 
\begin{equation}\label{eq:y_process}
    Y_i^u(t):=\ln \phi_i -\frac{1}{2}\int_0^tu_i(s)^2ds +\int_0^tu_i(s)dX_i(s),
    \end{equation}
and $\phi_i:=\pi_i/\pi_3$,    $i=1,2,3$. Applying Itô's formula on \eqref{eq:PhiY}--\eqref{eq:y_process}, yields under $\mathbb Q^u$

\begin{equation}\label{eq:phi_dynamics}
\begin{cases}
d\Phi^u_1(t) = \Phi^u_1(t)\left(u_1(t)\,d W^u_1(t) - u_3(t)\,d W^u_3(t)\right)\\
d\Phi^u_2(t) = \Phi^u_2(t)\left(u_2(t)\,d W^u_2(t) - u_3(t)\,d W^u_3(t)\right)
\end{cases}
\end{equation}
since the drifts
\[
    \Phi_i^u(t)(u_i^21_{\{\theta=i\}}+u_3^2(1_{\{\theta=3\}}-1))dt
\] 
vanish if $\theta=3$. Here $W^u_1(t)=X_1(t)$, $W^u_2(t)=X_2(t)$ and $W^u_3(t)=X_3(t)-\int_0^t u_3(s)ds$ are independent $(\mathbb Q^u/\mathbb F)$-Brownian motions.

\section{Rank-based strategies}\label{sec:rank}
To later derive our candidate value function in Section~\ref{sec:candidate}, we introduce rank-based strategies in this section, as our candidate controls are of this type. 
Given a control $u\in\mathcal U$, we first define the ranked processes by 
\begin{align}
    R^u_1(t)&:=\max\{\Phi_1^u(t),\Phi_2^u(t),1\},\\
    R^u_2(t)&:=\mathrm{mid}\{\Phi_1^u(t),\Phi_2^u(t),1\},\\
    R^u_3(t)&:=\min\{\Phi_1^u(t),\Phi_2^u(t),1\},
\end{align}
where for three real numbers $a$, $b$ and $c$ we let
\[\mathrm{mid}\{a,b,c\}:= \min\left\{\max\{a,b\}, \max\{a,c\}, \max\{b,c\}\right\}.\]  
Now, if there exist measurable functions $f_i:[0,T_0]\times(0,\infty)^3\to[0,1]$, $i=1,2,3$, with $f_1^2+f_2^2+f_3^2\equiv 1$ such that 
\[u(t)=(u_1(t),u_2(t),u_3(t))=\left\{
\begin{array}{ll}
(f_1, f_2,f_3) & \mbox{on }\{1\leq \Phi_2^u(t)\leq \Phi_1^u(t)\}\\
(f_1, f_3,f_2) & \mbox{on }\{\Phi_2^u(t)< 1\leq \Phi_1^u(t)\}\\
(f_2, f_1,f_3) & \mbox{on }\{1\leq \Phi_1^u(t)< \Phi_2^u(t)\}\\
(f_2, f_3,f_1) & \mbox{on }\{\Phi_2^u(t)\leq \Phi_1^u(t)< 1\}\\
(f_3, f_1,f_2) & \mbox{on }\{\Phi_1^u(t)< 1\leq \Phi_2^u(t)\}\\
(f_3, f_2,f_1) & \mbox{on }\{\Phi_1^u(t)< \Phi_2^u(t)< 1\},
\end{array}\right.\]
where each $f_i$ is of the form
\[f_i=f_i(t,R^u_1(t),R^u_2(t),R^u_3(t)),\]
we say that $u$ is a {\em rank-based} control. If moreover $f_i\equiv 1$ for some fixed index $i=1,2,3$, we call $u$ a {\em single-rank control}.

\begin{rem}
We note that $f_i$ specifies how much control to exert in the coordinate which is currently ranked $i$, $i=1,2,3$.
    Given a specification $(f_1,f_2,f_3)$, it is a non-trivial problem to determine whether there is a corresponding rank-based strategy $u$ that is admissible. 
\end{rem}

\begin{figure}[h]
\centering
\begin{minipage}{0.5\textwidth}
    \centering
    \includegraphics[width=\textwidth]{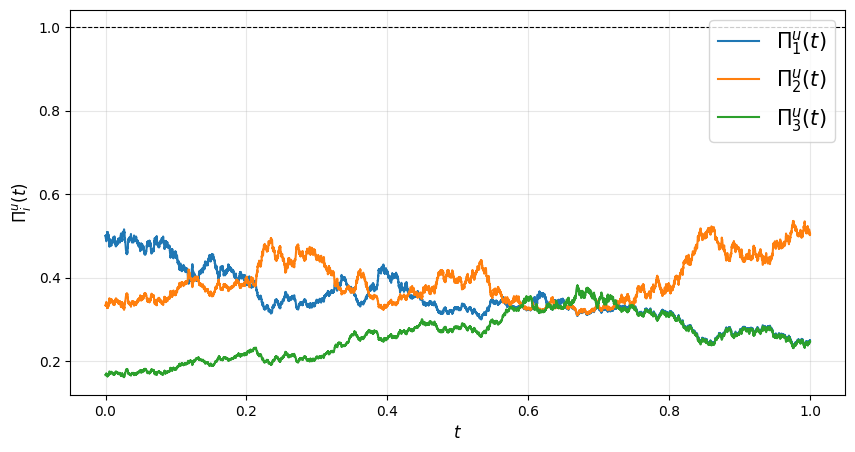}
\end{minipage}\hfill
\begin{minipage}{0.5\textwidth}
    \centering
    \includegraphics[width=\textwidth]{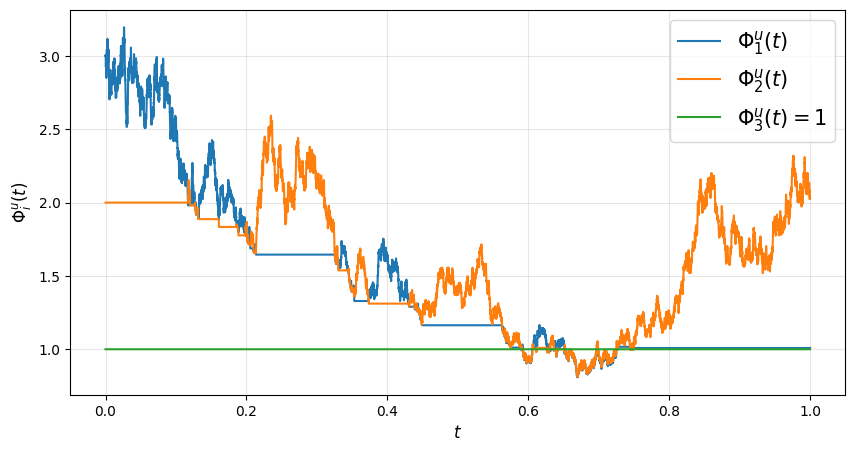}
\end{minipage}
\includegraphics[width=0.44\textwidth]{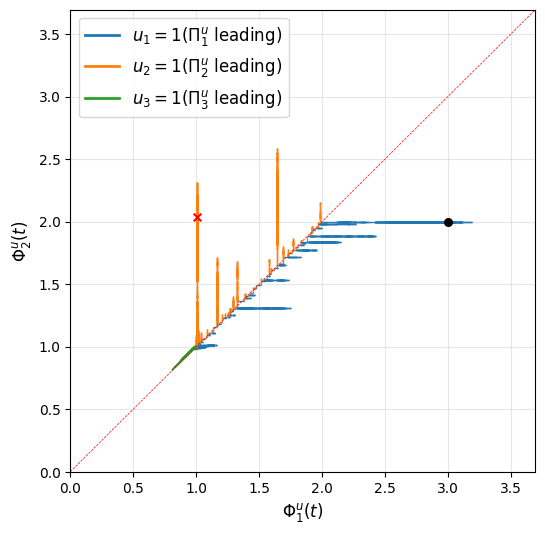}
\caption{Above: Visualization of a process controlled with FTL in $\Pi^u$-coordinates (left) and $\Phi^u$-coordinates (right) over time. Below: The same path plotted with $\Phi^u_1(t)$ and $\Phi^u_2(t)$ on the respective axes, where the state of the process is highlighted by a dot for $t=0$, and by a cross for $t=T$.}
\label{figFTL}
\end{figure}

\begin{figure}[b!]
\centering
\begin{minipage}{0.5\textwidth}
    \centering
    \includegraphics[width=\textwidth]{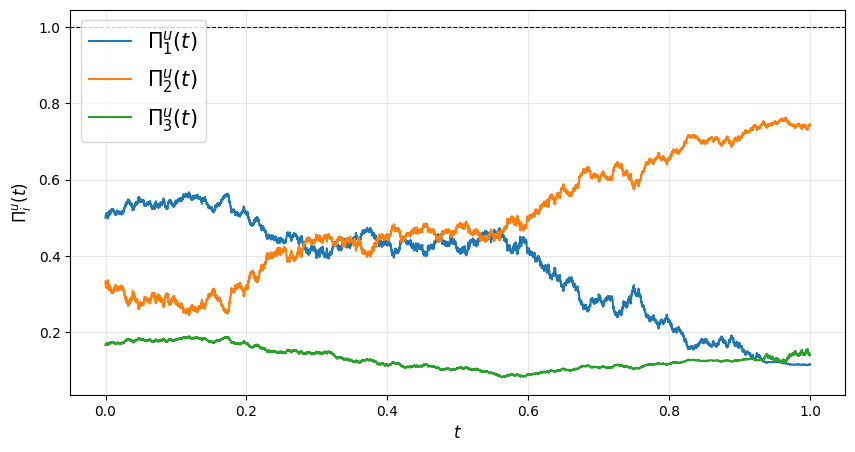}
\end{minipage}\hfill
\begin{minipage}{0.5\textwidth}
    \centering
    \includegraphics[width=\textwidth]{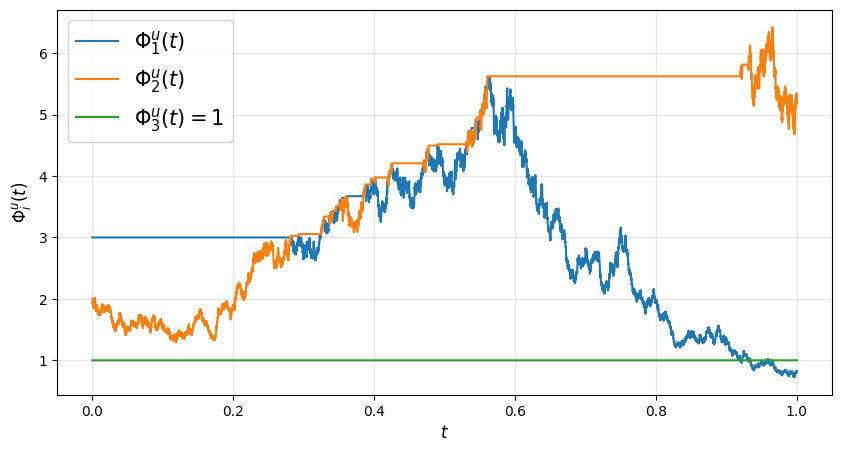}
\end{minipage}
\includegraphics[width=0.44\textwidth]{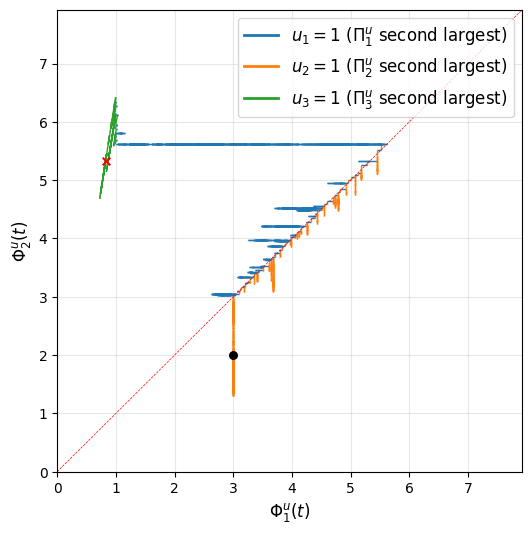}
\caption{Above: Visualization of a process controlled with FTRU in $\Pi^u$-coordinates (left) and $\Phi^u$-coordinates (right) over time. Below: The same process with $\Phi_1^u(t)$ and $\Phi_2^u(t)$ on the respective axes, where the state of the process is highlighted by a dot for $t=0$, and by a cross for $t=T$.}
\label{fig_FTRU}
\end{figure}

\subsection{Admissibility of single-rank controls}\label{sec:admissible}
In the remainder, we will only consider the three possible single-rank controls. In this section, we show the admissibility of these controls 
by constructing a continuous, $\mathbb F$-adapted process $Y$, from which we can define $u$ as a Borel-measurable function. Finally, we identify $Y=Y^{ u}$ where $Y^{ u}$ is the solution of \eqref{eq:y_process}, and it turns out that $Y^u$ is unique in law.\looseness=-1

For $y\in \mathbb R^3$, define the rank of the $i$th coordinate of $y$ by
\[\mathrm{rk}_i(y):=1+|\{j:y_j>y_i\}|+|\{j<i:y_j=y_i\}|\qquad i=1,2,3,\]
which resolves ties in favor of the lower index; e.g. if $y_1=y_3>y_2$, then $\mathrm{rk}(y)=(1,3,2)$.
Let us first consider the strategy FTRU corresponding to $(f_1,f_2,f_3)\equiv (0,1,0)$ in which one observes the second-largest coordinate at full speed at all times. Starting from a non-uniform prior (i.e. $\max\{\pi_1,\pi_2,\pi_3\}>1/3$), consider the equation
\begin{equation}\label{eq:Y_fts}
    Y_i(t)=\ln \phi_i-\frac{1}{2}\int_0^t 1_{\{\mathrm{rk}_i(Y(s))=2\}}ds+\int_0^t1_{\{\mathrm{rk}_i(Y(s))=2\}}dX_i(s),\qquad i=1,2,3.\end{equation}
Recalling that $X$ is a BM under $\mathbb P$, we find that the dynamics in \eqref{eq:Y_fts} are the same as in $(2.1)$ of \cite{IK} for the specification $\delta_2=-\frac{1}{2}$ and $\delta_1=\delta_3=0$, so by their construction in Section 2.2.3 and by their Theorem 2.2, \eqref{eq:Y_fts} admits a strong solution. 
To show that, \cite{IK} uses the solution to the perturbed Tanaka equation (see \cite{prokaj}) and the fact that under FTRU at most two coordinates can coincide at any given time if started away from the uniform prior. 
Now, given such a solution $Y$, define \[u_i(t):=1_{\{\mathrm{rk}_i(Y(t))=2\}}.\]
Then $u$ is $\mathbb F$-progressively measurable since $Y$ is (and $\mathrm{rk}$ is Borel), and hence $u\in \mathcal U$ since $u(t)$ is a unit vector for all $t\geq0$ by definition. Moreover, since $u_i=u_i^2$, we obtain $Y^u=Y$ by comparing \eqref{eq:Y_fts} with  \eqref{eq:y_process}. As $\Phi_i^u=e^{Y_i^u-Y_3^u}$ has the same rank as $Y_i^u$, i.e. $\mathrm{rk}_i(\Phi^u)=\mathrm{rk}_i(Y^u)$, $u$ defined above is the FTRU control, and thus, FTRU is an admissible strategy. 

If, however, $\pi_1=\pi_2=\pi_3=1/3$, the construction of \cite{IK} does not apply. The ranked process, i.e. the decreasing order statistic
$\max\{Y_1,Y_2,Y_3\}\geq \mathrm{mid}\{Y_1,Y_2,Y_3\}\geq \min\{Y_1,Y_2,Y_3\}$, is still given explicitly (cf. \cite[Sec. 2.2.1]{IK}). What breaks is the unique assignment of its components to the coordinates of $Y$. Similarly to the proof of \cite[Thm.~3.1(ii)]{IK}), we can assign the values of the ranked process at any time $\varepsilon>0$ to $Y$ by an independent, uniformly random permutation, and continue from there on with the strong solution from above. Taking $\varepsilon\rightarrow 0$ yields a weak solution to \eqref{eq:Y_fts}, i.e. a filtered probability space $(\Omega,\mathcal F,\mathbb F,\mathbb P)$ carrying an $\mathbb F$-Brownian motion $X$ and an $\mathbb F$-adapted process $Y$ satisfying \eqref{eq:Y_fts}. Hence, there also exists a probabilistic set-up in the definition of the scanning problem carrying such a pair $(X,Y)$. The same argument then shows that FTRU is an admissible control in the weak formulation. 

Moreover, similarly as in \cite{IK}, the solution $Y$ is unique in law. 
For an illustration of the dynamics of the $\Pi$-process and the corresponding $\Phi$-process under FTRU, see Figure~\ref{fig_FTRU}.

Now let us consider the FTL strategy, which corresponds to the specification $(f_1,f_2,f_3)\equiv (1,0,0)$, and amounts to following the coordinate with the largest posterior probability ratio at all times. By similar arguments as in \cite[Sec. 3]{IK}, one can show that FTL admits a strong solution to 
\begin{equation}\label{eq:Y_ftl}
    Y_i(t)=\ln \phi_i-\frac{1}{2}\int_0^t 1_{\{\mathrm{rk}_i(Y(s))=1\}}ds+\int_0^t1_{\{\mathrm{rk}_i(Y(s))=1\}}dX_i(s),\qquad i=1,2,3,\end{equation}
but only until $\tau:=\inf\{t\geq0:Y_1(t)=Y_2(t)=Y_3(t)\}$, which is reached with positive probability under FTL. After such a triple collision point, we have $\mathrm{mid}_jY_j(t)\equiv\min_jY_j(t)$ at all times $t\geq \tau$ (see \cite{ERZ}), and additional randomness is required to determine the process dynamics. 
A weak solution to \eqref{eq:Y_ftl} can be found regardless in the following way. Consider first the equation \begin{equation}\label{eq:Y_ftl_erz}
Y_i(t)=\ln \phi_i-\frac{1}{2}\int_0^t 1_{\{\mathrm{rk}_i(Y(s))=1\}}\,ds+\int_0^t1_{\{\mathrm{rk}_i(Y(s))=1\}}\,dB_0(s),\qquad i=1,2,3,
\end{equation} which is notably driven by a single one-dimensional Brownian motion $B_0$. By \cite[Thm.~1]{ERZ}, which treats the case without drift, (and by Girsanov's theorem) \eqref{eq:Y_ftl_erz} has a weak solution which is unique in law for every prior. Given such a solution $(Y,B_0)$, we enlarge the probability space to accommodate an independent three-dimensional Brownian motion $(B_1,B_2,B_3)$ and set
\[X_i(t):=\int_0^t1_{\{\mathrm{rk}_i(Y(s))=1\}}\,dB_0(s)+\int_0^t1_{\{\mathrm{rk}_i(Y(s))\neq1\}}\,dB_i(s),\qquad i=1,2,3.\]
By L\'evy's characterization, $X$ is a three-dimensional Brownian motion satisfying $1_{\{\mathrm{rk}_i(Y)=1\}}\,dX_i=1_{\{\mathrm{rk}_i(Y)=1\}}\,dB_0$, so $(Y,X)$ solves \eqref{eq:Y_ftl}. Conversely, every solution of \eqref{eq:Y_ftl} solves \eqref{eq:Y_ftl_erz} with $B_0:=\sum_i\int1_{\{\mathrm{rk}_i(Y)=1\}}\,dX_i$, so uniqueness in law carries over. Admissibility of FTL in the weak formulation follows as for FTRU.

For an illustration of the dynamics of FTL, see Figure~\ref{figFTL}. Admissibility of the last single-rank control $(f_1,f_2,f_3)\equiv(0,0,1)$, later referred to as Follow-the-Loser (FTLo, cf. Section~\ref{sec:loser}), follows by the same arguments as for FTL since $(Y,X)\mapsto(-Y,-X)$ turns Follow-the-Loser into FTL with drift $+\frac12$.

\begin{rem}
    The discussion above motivates why we consider a 
    weak formulation of the scanning problem, as
    FTL would not be admissible in a strong formulation. 
    Similarly, FTRU only gives a strong solution away from the uniform prior $\pi_1=\pi_2=\pi_3$; also, for problems in dimension $n>3$, FTRU can lead to triple collisions
    for any starting point, and there is no hope for strong solutions.
\end{rem}
    
\subsection{A symmetry property of single-rank strategies}

We conclude this section by deriving a crucial property of single-rank strategies. For this, let $T\in[0,T_0]$, and let $\hat u$ be a single-rank control. Denote 
\[V^{\hat u} (T,\phi_1,\phi_2):=\E^{\mathbb Q^{\hat u}}\left[\max\{\Phi^{\hat u}_1(T),\Phi^{\hat u}_2(T),1\}\right]\]
the corresponding value function, and similarly denote
\[P^{\hat u}(T,\pi_1,\pi_2,\pi_3):=\E^{\hat u}[\max\{\Pi_1^{\hat u}(T),\Pi_2^{\hat u}(T),\Pi_3^{\hat u}(T)\}]=\pi_3 V^{\hat u}(T,\phi_1,\phi_2),\]
where, as in Remark~\ref{rem:weak}, the supremum over all probabilistic set-ups with $\mathbb P(\theta=i)=\pi_i$ is suppressed in the notation.
By relabelling coordinates, we obtain the following symmetry in $P^{\hat u}$.

\begin{lem}\label{lem:rank}
    Let $P^{\hat u}$ be the value of FTL (or more generally, of any single-rank control $\hat u$). Then, for any permutation $\sigma=(\sigma(1),\sigma(2),\sigma(3))$ of the prior $\pi$ we have
    \begin{equation}
        P^{\hat u}(T,\pi_1,\pi_2,\pi_3)=P^{\hat u}(T,\pi_{\sigma(1)},\pi_{\sigma(2)},\pi_{\sigma(3)}).
    \end{equation}
\end{lem}

\begin{proof}
   Fix a permutation $\sigma$, and a probabilistic set-up $(\Omega,\mathcal F,\mathbb F,\mathbb G,\mathbb P,X,\theta)$. On the same space, consider
\[\tilde X:=\sigma X,\qquad \tilde\theta:=\sigma^{-1}(\theta),
\]
where we denote $\sigma x:=(x_{\sigma(1)},x_{\sigma(2)},x_{\sigma(3)})$ for $x\in\mathbb R^3$. Then $\tilde X$ is an $(\mathbb F,\mathbb P)$-Brownian motion, and $\tilde\theta$ is carried by $\mathbb G$, independent of $\mathbb F$, with $\mathbb P(\tilde\theta=i)=\pi_{\sigma(i)}$. Hence
$(\Omega,\mathcal F,\mathbb F,\mathbb G,\mathbb P,\tilde X,\tilde\theta)$ is a valid set-up with prior $\sigma\pi$, which we refer to as the relabelled set-up. With slight abuse of notation, we regard $\hat u$ as a function of $\Pi^{\hat u}$ here, as it has the same ranks as $\Phi^{\hat u}$. Note that a rank-based control $\hat u$ implies that $\hat u(\sigma x)=\sigma\hat u(x)$ whenever the entries of $x$ are distinct. For single-rank controls, ties are irrelevant for this equality, i.e. $\hat u(\sigma\Pi^{\hat u}(t))=\sigma\hat u(\Pi^{\hat u}(t))$ holds $\mathbb P$-a.s. for Lebesgue-a.e. $t\in[0,T_0]$. (This is clear for ties between the two unobserved coordinates. If, however, the controlled $\Pi_i^{\hat u}$ is tied with another $\Pi_j^{\hat u}$, such ties occupy zero Lebesgue time by the occupation times formula, as $\log(\Pi_i^{\hat u}/\Pi_j^{\hat u})$ has quadratic variation rate $\hat u_i^2+\hat u_j^2=1$.)  
Consequently, the control $\hat u(\sigma \Pi^{\hat u})\in \mathcal U$ remains admissible on the relabelled set-up, and 
$\tilde X=\sigma X$ is controlled by $\sigma\hat u(\Pi^{\hat u})$, so the exact same processes are controlled (with the same speed) before and after relabelling. Moreover, by reindexing $j=\sigma(i)$, it holds that
\[\sum_{i=1}^3\hat u_i(\sigma\Pi^{\hat u}) 1_{\{\tilde\theta=i\}}\,d\tilde X_i=\sum_{j=1}^3\hat u_j(\Pi^{\hat u}) 1_{\{\theta=j\}}\,dX_j,\]
and similar for the $ds$ terms, so the relabelled set-up is governed by the same measure $\mathbb P^{\hat u}$, i.e.
\[\exp\biggl\{-\frac{1}{2}\sum_{i=1}^3\int_0^{T_0} 1_{\{\tilde\theta=i\}}\hat u_i^2(\sigma\Pi^{\hat u}(s))\,ds+\sum_{i=1}^3\int_0^{T_0} 1_{\{\tilde\theta=i\}}\hat u_i(\sigma\Pi^{\hat u}(s))\,d\tilde X_i(s)\biggr\}=\frac{d\mathbb P^{\hat u}}{d\mathbb P}.\]
The posterior belief about $\tilde \theta$ is
\[\tilde\Pi^{\hat u}_i(t):=\mathbb P^{\hat u}(\tilde\theta=i\,|\,\mathcal F(t))=\mathbb P^{\hat u}(\theta=\sigma(i)\,|\,\mathcal F(t))=\Pi^{\hat u}_{\sigma(i)}(t),\]
implying that $\hat u(\sigma\Pi^{\hat u})=\hat u(\tilde\Pi^{\hat u})$, so the control in the relabelled set-up is indeed the original $\hat u$. By the symmetry of the maximum function, the payoff of $\hat u$ on the relabelled set-up is
\[
P^{\hat u}(T,\sigma\pi)
=\E^{\hat u}\Big[\max_i\tilde\Pi^{\hat u}_i(T)\Big]
=\E^{\hat u}\Big[\max_i\Pi^{\hat u}_i(T)\Big]
=P^{\hat u}(T,\pi),
\] where the outer equalities hold since $\Pi^{\hat u}$ is a function of $Y^{\hat u}$, whose law is unique for single-rank controls as discussed in Section~\ref{sec:admissible}.
\end{proof}

\section{A candidate value function}
\label{sec:candidate}
In this section, we construct a candidate value function $\hat V$ for the problem \eqref{eq:value_function} by first deriving a boundary value problem and then solving it using probabilistic arguments. The derivation is based on restricting the state space to $1\leq\phi_2\leq\phi_1$, where the dynamics under FTL simplify further. Suitable boundary conditions then follow from the symmetry of the value for single-rank controls established in Lemma~\ref{lem:rank}. 
We finally solve the boundary value problem using a probabilistic representation in terms of an auxiliary degenerate diffusion, which can be constructed explicitly since it is perturbed in only one direction. The verification that $\hat V\equiv V$ for $V$ defined in \eqref{eq:value_function} follows in Section~\ref{sec:ver}.

\subsection{Derivation of a boundary value problem}
  
As in Section~\ref{sec:rank}, we consider a fixed single-rank strategy $\hat u$, i.e. where $\hat u_i$ only depends on the relative rank of $\Phi^{\hat u}_i$ among $\{\Phi^{\hat u}_1,\Phi^{\hat u}_2,1\}$, and its corresponding value function
\[V^{\hat u} (T,\phi_1,\phi_2)=\E^{\mathbb Q^{\hat u}}\left[\max\{\Phi^{\hat u}_1(T),\Phi^{\hat u}_2(T),1\}\right]=\frac{1}{\pi_3}P^{\hat u}(T,\pi_1,\pi_2,\pi_3).\]

Now we apply the symmetry in $P^{\hat u}$ obtained in Lemma~\ref{lem:rank} to derive two boundary conditions for our candidate value function. We first consider relabelling the coordinates $X_1\leftrightarrow X_2$, i.e.
the permutation $\sigma=(2,1,3)$, which gives
\begin{equation}\label{eq:P_sym}
    V^{\hat u}(T,\phi_1,\phi_2)=\frac{1}{\pi_3}P^{\hat u}(T,\pi_1,\pi_2,\pi_3)=\frac{1}{\pi_3}P^{\hat u}(T,\pi_2,\pi_1,\pi_3)=V^{\hat u}(T,\phi_2,\phi_1).
\end{equation}
Assuming sufficient regularity of $V^{\hat u}$, we thus have
\begin{equation}\label{eq:bdr_diag}
    \frac{\partial V^{\hat u}}{\partial \phi_1}=\frac{\partial V^{\hat u}}{\partial \phi_2} \qquad \text{for } \phi_1=\phi_2.
    \end{equation}
Moreover, by relabelling $X_1\leftrightarrow X_3$, so $\sigma=(3,2,1)$ in Lemma~\ref{lem:rank}, we obtain
\begin{equation}\label{hom}
    V^{\hat u}(T,\phi_1,\phi_2)=\frac{P^{\hat u}(T,\pi_1,\pi_2,\pi_3)}{\pi_3}=\frac{\pi_1}{\pi_3}\frac{P^{\hat u}\left(T,\pi_3,\pi_2,\pi_1\right)}{\pi_1}=\phi_1V^{\hat u}\left(T,\frac{1}{\phi_1},\frac{\phi_2}{\phi_1}\right)
\end{equation}
and, in particular, 
\[V^{\hat u}(T,\phi_1,1)=\phi_1 V^{\hat u}\left(T,\frac{1}{\phi_1},\frac{1}{\phi_1}\right)\]
for $\phi_1>1$. Consequently, for $\phi_1\not=1$,
\[\frac{V^{\hat u}(T,\phi_1,1)-V^{\hat u}(T,1,1)}{\phi_1-1}=V^{\hat u}\left(T,\frac{1}{\phi_1},\frac{1}{\phi_1}\right) +\frac{V^{\hat u}(T,\frac{1}{\phi_1},\frac{1}{\phi_1})-V^{\hat u}(T,1,1)}{\phi_1-1},\]
and taking limits as $\phi_1\to 1$ 
(again, assuming sufficient regularity) one finds that
\[\frac{\partial V^{\hat u}}{\partial \phi_1}(T,1,1)=V^{\hat u}(T,1,1)-\frac{\partial V^{\hat u}}{\partial \phi_1}(T,1,1)-\frac{\partial V^{\hat u}}{\partial \phi_2}(T,1,1).\]
Using 
\eqref{eq:bdr_diag} at $\phi_1=\phi_2=1$, we thus expect to have  
\[\frac{\partial V^{\hat u}}{\partial \phi_1}(T,1,1)=\frac{1}{3}V^{\hat u}(T,1,1).\]
The condition above at $\phi_1=\phi_2=1$ is related to {\em Feller’s elastic boundary condition} for the first coordinate of a two-dimensional diffusion. More specifically, recall (cf., e.g., \cite[Exercise X.1.15]{RY}) that for a real-valued Markov process $Y(t)$ reflected upwards at $y$ (so that $Y(t)\geq y$ at all times), one can construct the killed process 
\[\tilde Y(t)=\left\{\begin{array}{cl}
Y(t) & \mbox{on }\{\lambda L^{y}(t)< e\}\\
\Delta & \mbox{on }\{\lambda L^{y}(t)\geq e\}.\end{array}\right.\]
Here $e$ is a random variable that is exponentially distributed with parameter 1 and independent of $Y$, the process $L^{y}$ is the local time 
of $Y$ at the reflection point $y$, $\lambda>0$ is a given constant and $\Delta$ is a cemetery state. The infinitesimal generator of $\tilde Y$ then coincides with the infinitesimal generator of $Y$ on the space of functions $u$ with $u'_+(y)=\lambda u(y)$. 

We now specialize our heuristic discussion to the case when the single-rank strategy $\hat u$ is FTL, and we
denote $\hat V$ the candidate value for FTL. 
By the symmetry arguments above, it suffices to determine $\hat V$ in the (infinite) triangle $1\leq \phi_2\leq \phi_1$. As a consequence of this restriction, the dynamics of the $\Phi^u$ process in \eqref{eq:phi_dynamics} are of a particularly simple form, since  FTL inside the triangle implies that \mbox{$\hat u=(1,0,0)$}, so only the first coordinate moves. 
Hence, one expects 
$\hat V$ to solve the boundary value problem
\begin{equation}\label{PDE}
\left\{\begin{array}{ll}
\frac{\partial \hat V}{\partial T}(T,\phi_1,\phi_2)= \frac{1}{2}\phi_1^2 \frac{\partial^2 \hat V}{\partial\phi_1^2}(T,\phi_1,\phi_2) & 1\leq \phi_2\leq \phi_1\\
\hat V(0,\phi_1,\phi_2)=\phi_1 & 1\leq \phi_2\leq \phi_1\\
\frac{\partial \hat V}{\partial \phi_1}(T,\phi_1,\phi_2) =\frac{\partial \hat V}{\partial \phi_2}(T,\phi_1,\phi_2) & \phi_1=\phi_2\geq 1\\
\frac{\partial \hat V}{\partial \phi_1}(T,\phi_1,\phi_2)=\frac{1}{3}\hat V (T,\phi_1,\phi_2)& \phi_1=\phi_2=1\end{array}\right.\end{equation}
where the first equation in \eqref{PDE} is motivated by dynamics under FTL inside the triangle \eqref{eq:phi_dynamics}, the initial condition comes from the restriction on $1\leq\phi_2\leq\phi_1$, and the two boundary conditions are derived from the symmetry property as motivated above.

\subsection{Solving the boundary value problem}

To construct the solution $\hat V$ of \eqref{PDE}, we introduce an auxiliary two-dimensional stochastic process $(S_1,S_2)$
which fulfills $1\leq S_2(t)\leq S_1(t)$ at all times. Given the specific form of the differential operator in \eqref{PDE}, we see that $(S_1,S_2)$ should be chosen so that $S_1$ behaves locally like geometric Brownian motion with drift 0 and volatility 1 if $S_1>S_2$. Whenever $S_1=S_2>1$, the boundary condition \eqref{eq:bdr_diag} forces the process $(S_1,S_2)$ to be reflected on the diagonal with reflection direction $(1,-1)$. 
Moreover, after the first time $S_1$ reaches 1, the process $(S_1,S_2)$ needs to reflect at the point $(1,1)$ in the direction $(1,0)$ by the elastic boundary condition. (In fact, after this time we have $S_2\equiv1$.)

The killing in the elastic boundary condition together with the initial condition in \eqref{PDE} leads to the specification
\begin{equation}\label{eq:proposed_sol}
    \hat V(T,\phi_1,\phi_2)=\E[e^{-\frac{1}{3}L_2(T)}S_1(T)],
\end{equation}
where, by the discussion above,
\begin{equation}\label{S}
\begin{cases}
dS_1(t) = S_1(t)dW(t)+\frac{1}{2}1_{\{S_2(t)>1\}}dL_1(t) +dL_2(t)\\
dS_2(t) = -\frac{1}{2}1_{\{S_2(t)>1\}}dL_1(t)
\end{cases}
\end{equation}
with $S_1(0)=\phi_1\geq \phi_2\geq 1$ and $S_2(0)=\phi_2$. Here 
$W$ is a Brownian motion on some probability space with probability measure $\mathbb P$ and expectation $\E$,
$L_1$ is the local time of $S_1-S_2$ at 0, and $L_2$ is the local time of $S_1$ at 1.
The process $S_1$ is a {\em perturbed geometric Brownian motion} (equivalently, the exponential of a perturbed linear Brownian motion, cf. \cite{PW}) which is pushed only in one direction (as in \cite{D} and \cite{EMO}), and can be constructed explicitly. To do so, let 
\begin{equation}\label{Z}
Z(t)=-\frac{t}{2}+W(t),
\end{equation}
and set 
\begin{equation}\label{uZ}
\underline Z(t)=\inf_{0\leq s\leq t}Z(s).
\end{equation}
We then find the explicit solution of \eqref{S} to be
\[\left\{\begin{array}{l}
S_1(t)=\phi_1\exp\left\{Z(t)+\frac{1}{2}(\ln\frac{\phi_2}{\phi_1}-\underline Z(t))^++\frac{1}{2}(-\ln(\phi_1\phi_2)-\underline Z(t))^+\right\}\\
S_2(t) =  \phi_2\exp\left\{ -\frac{1}{2}(\ln\frac{\phi_2}{\phi_1}-\underline Z(t))^++\frac{1}{2}(-\ln(\phi_1\phi_2)-\underline Z(t))^+\right\}.
\end{array}\right.\]
Equivalently,
\[S_1(t)=\left\{\begin{array}{cl}
\phi_1\exp\left\{Z(t)\right\}  & 0\leq t\leq \tau_2\\
(\phi_1\phi_2)^{1/2}\exp\left\{Z(t)-\frac{\underline Z(t)}{2}\right\} & \tau_2<t\leq\tau_3 \\
\exp\left\{Z(t)-\underline Z(t)\right\} & \tau_3<t<\infty
\end{array}\right.\]
and
\[S_2(t)=\left\{\begin{array}{cl}
\phi_2 & 0\leq t\leq \tau_2\\
(\phi_1\phi_2)^{1/2}\exp\left\{\frac{\underline Z(t)}{2}\right\} & \tau_2<t\leq\tau_3 \\
1 & \tau_3<t<\infty,
\end{array}\right.\]
where 
\begin{eqnarray*}
\tau_2 &=& \inf\{t\geq 0:S_1(t)=\phi_2\}\\
&=& 
\inf\{t\geq 0:Z(t)\leq \ln\frac{\phi_2}{\phi_1}\}
\end{eqnarray*}
and
\begin{eqnarray*}
\tau_3 &=& \inf\{t\geq 0:S_1(t)=1\}\\
&=& 
\inf\{t\geq 0:Z(t)\leq -\ln(\phi_1\phi_2)\}.
\end{eqnarray*}

Now, recall the joint density 
\[\mathbb P(\underline Z(t)\in dy, Z(t)\in dz) =
\frac{2}{t^{3/2}}(z-2y) e^{y-z}
\varphi\left(\frac{z-2y-\frac{t}{2}}{\sqrt t}\right)dydz\]
for $y\leq z\wedge 0$
of the drifted Brownian motion $Z$ and its running minimum (see, e.g., \cite[p.252]{BS}).
We can thus calculate the expectation in \eqref{eq:proposed_sol} by decomposing it into the three different regimes in the definition of $S_1$. We have
\begin{eqnarray*}
\hat U_1 &:=&\E\left[S_1(T) 1_{\{ T< \tau_2\}}\right] \\
&=& \int_{\ln\frac{\phi_2}{\phi_1}}^{0}\int_y^\infty 
\frac{2\phi_1}{T^{3/2}}(z-2y) e^{y}
\varphi\left(\frac{z-2y-\frac{T}{2}}{\sqrt T}\right)dzdy\\
&=& \int_{\ln\frac{\phi_2}{\phi_1}}^{0}
\frac{2\phi_1}{\sqrt T} e^{y}
\varphi\left(\frac{y+\frac{T}{2}}{\sqrt T}\right) + \phi_1 e^y N\left(\frac{y+\frac{T}{2}}{\sqrt T} \right)dy\\
&=& \int_{\ln\frac{\phi_2}{\phi_1}}^{0}
\frac{\phi_1}{\sqrt T} e^{y}
\varphi\left(\frac{y+\frac{T}{2}}{\sqrt T}\right) dy + \phi_1 N\left(\frac{\sqrt T}{2}\right)
-\phi_2 N\left(\frac{\ln\frac{\phi_2}{\phi_1}+\frac{T}{2}}{\sqrt T}\right)\\
&=& \phi_1 N\left(\frac{\ln\frac{\phi_1}{\phi_2}+\frac{T}{2}}{\sqrt T}\right) -\phi_2 N\left(\frac{\ln\frac{\phi_2}{\phi_1}+\frac{T}{2}}{\sqrt T}\right),
\end{eqnarray*}
where 
\[\varphi(x)=\frac{1}{\sqrt{2\pi}}e^{-\frac{x^2}{2}}\quad\&\quad
N(x)=\int_\infty^x \varphi(y)\,dy.\]
Using similar calculations, we obtain
\begin{eqnarray*} 
\hat U_2 &:=& \E[S_1(T) 1_{\{\tau_2\leq T< \tau_3\}}]\\
&=& \int_{-\ln(\phi_1\phi_2)}^{\ln\frac{\phi_2}{\phi_1}}\int_y^\infty 
\frac{2\sqrt{\phi_1\phi_2}}{T^{3/2}}(z-2y) e^{\frac{y}{2}}
\varphi\left(\frac{z-2y-\frac{T}{2}}{\sqrt T}\right)dzdy\\
&=& 2\phi_2 N\left(\frac{\ln\frac{\phi_2}{\phi_1}+\frac{T}{2}}{\sqrt T}\right) -
2 N\left(\frac{-\ln(\phi_1\phi_2)+\frac{T}{2}}{\sqrt T}\right)
\end{eqnarray*}
and
\begin{eqnarray*} 
\hat U_3 &:=& \E[e^{-\frac{1}{3}(\ln(\phi_1\phi_2)-\underline Z(T))}S_1(T) 1_{\{T\geq \tau_3\}}]\\
&=& \int^{-\ln(\phi_1\phi_2)}_{-\infty}\int_y^\infty 
\frac{2(\phi_1\phi_2)^{1/3}}{T^{3/2}}(z-2y) e^{\frac{y}{3}}
\varphi\left(\frac{z-2y-\frac{T}{2}}{\sqrt T}\right)dzdy\\
&=& 3 N\left(\frac{-\ln(\phi_1\phi_2)+\frac{T}{2}}{\sqrt T}\right) -
(\phi_1\phi_2)^{1/3}e^{-T/9} N\left(\frac{-\ln(\phi_1\phi_2)+\frac{T}{6}}{\sqrt T}\right).
\end{eqnarray*}
The candidate value function $\hat V$ is thus given for $1\leq \phi_2\leq \phi_1$ and $T>0$ by
\begin{align}\label{eq:value_construction}
    \hat V(T,\phi_1,\phi_2) &= \hat U_1 + \hat U_2 + \hat U_3 \\
    &=  \phi_1 N\left(\frac{\ln\frac{\phi_1}{\phi_2}+\frac{T}{2}}{\sqrt{T}}\right)+ \phi_2 N\left(\frac{\ln\frac{\phi_2}{\phi_1}+\frac{T}{2}}{\sqrt{T}}\right) \\
    & \hspace{4mm}+N\left(\frac{-\ln(\phi_1\phi_2)+\frac{T}{2}}{\sqrt{T}}\right)
    - (\phi_1\phi_2)^{1/3}e^{-T/9} N\left(\frac{-\ln(\phi_1\phi_2)+\frac{T}{6}}{\sqrt{T}}\right).
\end{align}

Finally, we extend the definition of 
$\hat V$ to the domain $[0,T_0]\times (0,\infty)^2$ as follows. 
Let $\hat V$ for $T>0$ be given by (cf. property~\eqref{hom})
\begin{equation}\label{eq:def_v_full}
\hat V(T,\phi_1,\phi_2):=\min\{1,\phi_1,\phi_2\} \hat V\left(T,\frac{\max\{1,\phi_1,\phi_2\}}{\min\{1,\phi_1,\phi_2\}}, \frac{\mathrm{mid}\{1,\phi_1,\phi_2\}}{\min\{1,\phi_1,\phi_2\}}\right),
 \end{equation} 
 where $\hat V$ on the RHS is given by the expression in \eqref{eq:value_construction} above.
 Also, for $T=0$ by $\hat V(0,\phi_1,\phi_2):=\max\{1,\phi_1,\phi_2\}$, coinciding with the limit of $\hat V$ in \eqref{eq:def_v_full} as $T\rightarrow 0$. 

\begin{rem}
By the same arguments as above we can construct a boundary value problem in case FTRU is used. Indeed, a similar reasoning as above would give a candidate value function $\hat V$ on the infinite triangle $1\leq \phi_2\leq\phi_1$ that satisfies
\begin{equation}\label{PDE_FTS}
\left\{\begin{array}{ll}
\frac{\partial \hat V}{\partial T}(T,\phi_1,\phi_2)= \frac{1}{2}\phi_2^2\frac{\partial^2 \hat V}{\partial\phi_2^2}(T,\phi_1,\phi_2) & 1\leq \phi_2\leq \phi_1\\
\hat V(0,\phi_1,\phi_2)=\phi_1 & 1\leq \phi_2\leq \phi_1\\
\frac{\partial \hat V}{\partial \phi_1}(T,\phi_1,\phi_2)=\frac{\partial \hat V}{\partial \phi_2}(T,\phi_1,\phi_2) & 1\leq\phi_2=\phi_1\\
\frac{\phi_1}{2}\frac{\partial \hat V}{\partial \phi_1}(T,\phi_1,\phi_2)+\frac{\partial \hat V}{\partial \phi_2}(T,\phi_1,\phi_2)=\frac{1}{2}\hat V(T,\phi_1,\phi_2) & 1=\phi_2\leq\phi_1.\end{array}\right.\end{equation}
The boundary condition at the diagonal is the same as before, and the elastic boundary condition along $\phi_2=1$
can be derived using \eqref{hom}.
To solve this, we could construct a stochastic process $(S_1,S_2)$, where now
only the second coordinate $S_2$ moves in the interior since FTRU corresponds to $u=(0,1,0)$ on the triangle. Moreover, $S_2$ would be reflected both from above at the running maximum when $S_2=S_1$ and from below at times where $1= S_2$. 
In view of the last boundary condition, the process $(S_1, S_2)$ should reflect at the line $\phi_2=1$ with reflection direction $(\frac{\phi_1}{2},1)$. 
Although this double reflection has prevented us from finding an explicit solution $(S_1, S_2)$ to the corresponding reflected system on $1\leq\phi_2\leq\phi_1$, we find below that $\hat V$ from \eqref{eq:value_construction} actually solves \eqref{PDE_FTS}, and in particular, satisfies the new boundary condition along $\phi_2=1$ (see Lemma~\ref{derivatives} for the derivatives). 
\end{rem}

\section{Verification}
\label{sec:ver}
It remains to verify that our candidate $\hat V$ is indeed the value function of the scanning problem defined in \eqref{eq:value_function}. We provide such a verification result in Theorem~\ref{verification}. 
Moreover, we show that both FTL and FTRU are optimal strategies. To achieve this, we first calculate some derivatives of $\hat V$.

\begin{lem}\label{derivatives}
On the region $1\leq \phi_2\leq \phi_1$ we have
\[\frac{\partial \hat V}{\partial \phi_1}(T,\phi_1,\phi_2)= N\left(d_1\right)-\frac{\phi_2^{1/3}}{3\phi_1^{2/3}}e^{-T/9}N \left(d_4\right),\]
\[\frac{\partial \hat V}{\partial \phi_2}(T,\phi_1,\phi_2)=N\left(d_2\right)
-\frac{\phi_1^{1/3}}{3\phi_2^{2/3}}e^{-T/9} N\left(d_4\right)\]
and 
\[
\frac{\partial \hat V}{\partial T}(T,\phi_1,\phi_2) = \frac{1}{9}(\phi_1\phi_2)^{1/3}e^{-T/9}N \left(d_4\right)
+ \frac{\phi_1}{2\sqrt T}\varphi\left(d_1\right)  + \frac{1}{6\sqrt T}\varphi\left(d_3\right) .
\]
where
\[d_1=\frac{\ln\frac{\phi_1}{\phi_2}+\frac{T}{2}}{\sqrt T}, \quad 
d_2=\frac{\ln\frac{\phi_2}{\phi_1}+\frac{T}{2}}{\sqrt T},\quad
d_3=\frac{-\ln(\phi_1\phi_2)+\frac{T}{2}}{\sqrt T},\quad
d_4= \frac{-\ln(\phi_1\phi_2)+\frac{T}{6}}{\sqrt T}.\]
Moreover, 
\[
   \frac{\partial^2 \hat V}{\partial\phi_1^2}(T,\phi_1,\phi_2) = \frac{1}{\phi_1\sqrt T}\varphi\left(d_1\right) 
+ \frac{2\phi_2^{1/3}}{9\phi_1^{5/3}}e^{-T/9}N\left(d_4\right)
+ \frac{1}{3\sqrt T \phi_1^2}\varphi\left(d_3\right),
\]
\[
   \frac{\partial^2 \hat V}{\partial\phi_2^2}(T,\phi_1,\phi_2) = \frac{1}{\phi_2\sqrt T}\varphi\left(d_2\right) 
+ \frac{2\phi_1^{1/3}}{9\phi_2^{5/3}}e^{-T/9}N\left(d_4\right)
+ \frac{1}{3\sqrt T \phi_2^{2}}\varphi\left(d_3\right)
\]
and 
\[
  \frac{\partial^2\hat  V}{\partial\phi_1\partial\phi_2}(T,\phi_1,\phi_2) = \frac{-1}{\phi_2\sqrt T}\varphi\left(d_1\right) 
- \frac{e^{-T/9}}{9(\phi_1\phi_2)^{2/3}}N\left(d_4\right)
+ \frac{1}{3\sqrt T \phi_1\phi_2}\varphi\left(d_3\right).
\]
\end{lem}

\begin{proof}
Straightforward differentiation of the value
\[    \hat V(T,\phi_1,\phi_2) =  \phi_1 N\left(d_1\right)+ \phi_2 N\left(d_2\right) 
    + N\left(d_3\right)
    - (\phi_1\phi_2)^{1/3}e^{-T/9} N\left(d_4\right)
\]
gives
\begin{eqnarray*}
    \frac{\partial \hat V}{\partial \phi_1}(T,\phi_1,\phi_2)&=& N\left(d_1\right)+\frac{1}{\sqrt T}\varphi\left(d_1\right)-\frac{\phi_2}{\phi_1\sqrt T} \varphi\left(d_2\right)
    -\frac{1}{\phi_1\sqrt T}\varphi\left(d_3\right)
    \\ && -\frac{\phi_2^{1/3}}{3\phi_1^{2/3}}e^{-T/9}N \left(d_4\right)
    +\frac{\left(\phi_1\phi_2\right)^{1/3}}{\phi_1 \sqrt T}e^{-T/9}\varphi\left(d_4\right)\,.
\end{eqnarray*} 
However, from the definition of the density function $\varphi$ one directly derives the two identities
\[  \varphi\left(d_1\right)=\frac{\phi_2}{\phi_1}\varphi\left(d_2\right) \]
    and
\[ \varphi\left(d_3\right) =e^{-T/9}\left(\phi_1\phi_2\right)^{1/3}\varphi\left(d_4\right)\,,\]
which lead to cancellation of the respective terms and hence to the more compact form of $\frac{\partial \hat V}{\partial \phi_1}$ stated in the lemma. The formulas for the other derivatives follow from similar straightforward calculations, and the details are omitted. 
\end{proof}

For the verification result below, we additionally use the following bounds on the first spatial derivatives.

\begin{lem}\label{lem:derivative_bound}
    Both first spatial derivatives are bounded on the region $1\leq \phi_2\leq \phi_1$. In fact, we have
\begin{align}
     0\leq \frac{\partial \hat V}{\partial\phi_1}(T,\phi_1,\phi_2) \leq 1\quad\quad  \& \quad \quad 0\leq \frac{\partial \hat V}{\partial\phi_2}(T,\phi_1,\phi_2)\leq 1.
\end{align}
\end{lem}

\begin{proof}
    On the region $1\leq\phi_2\leq\phi_1$, the upper bound 1 on both derivatives is immediate using the expressions from Lemma~\ref{derivatives}
    since $N(x)\leq 1$. Moreover, the first lower bound follows by
    \[\frac{\partial \hat V}{\partial \phi_1}(T,\phi_1,\phi_2)\geq N\left(\frac{\ln\frac{\phi_1}{\phi_2}+\frac{T}{2}}{\sqrt T}\right) -\frac{1}{3} \geq \frac{1}{6}\]
    since $\phi_1\geq\phi_2$. For the second lower bound, recall the classical estimate 
    \[-x\leq\frac{\varphi(x)}{N(x)}, \quad x\in\mathbb R\]
    for the inverse Mills ratio, and note that $(\ln N(x))'=\frac{\varphi(x)}{N(x)}$. 
    Then, since $d_4\leq d_2$, we have
    \[\ln N(d_2)-\ln N(d_4)=\int_{d_4}^{d_2}\frac{\varphi(x)}{N(x)}dx
    \geq \frac{d_4^2-d_2^2}{2}\geq\frac{\ln \frac{\phi_1}{\phi_2^2}}{3}-\frac{T}{9}.\]
    It follows that
    \[N(d_2)\geq\frac{\phi_1^{1/3}}{\phi_2^{2/3}}e^{-T/9}N(d_4),\]
    which implies that 
    \[\frac{\partial \hat V}{\partial \phi_2}(T,\phi_1,\phi_2)\geq 0\]
    as claimed. 
\end{proof}

It follows immediately from Lemma~\ref{derivatives} that 
\[-\frac{\partial \hat V}{\partial T}+\frac{\phi_1^2}{2}\frac{\partial^2 \hat V}{\partial\phi_1^2}=0,\]
\[-\frac{\partial \hat V}{\partial T}+\frac{\phi_2^2}{2}\frac{\partial^2 \hat V}{\partial\phi_2^2}=0\]
and 
\begin{eqnarray*}
    -\frac{\partial \hat V}{\partial T}+\frac{1}{2}\phi_1^2\frac{\partial^2 \hat V}{\partial\phi_1^2}+\frac{1}{2}\phi_2^2\frac{\partial^2 \hat V}{\partial\phi_2^2}+\phi_1\phi_2\frac{\partial^2 \hat V}{\partial\phi_1\partial\phi_2} &=&
    \frac{1}{2\sqrt T}\varphi\left(d_3\right) 
    - \frac{\phi_1}{2\sqrt T}\varphi\left(d_1\right) \\
    &=& \frac{1}{2\sqrt T}\varphi\left(d_3\right) \left(1-e^{\frac{2\ln\phi_1\ln\phi_2}{T}}\right)\leq 0
\end{eqnarray*}
for $1\leq \phi_2\leq \phi_1$.
We also note that if $u_1^2+u_2^2+u_3^2=1$, then 
\begin{eqnarray*}
   && \hspace{-15mm}-\frac{\partial \hat V}{\partial T}+u_1^2\frac{\phi_1^2}{2}\frac{\partial^2 \hat V}{\partial\phi_1^2} + u_2^2\frac{\phi_2^2}{2}\frac{\partial^2 \hat V}{\partial\phi_2^2}+u_3^2\left( \frac{1}{2}\phi_1^2\frac{\partial^2 \hat V}{\partial\phi_1^2}+\frac{1}{2}\phi_2^2\frac{\partial^2 \hat V}{\partial\phi_2^2}+\phi_1\phi_2\frac{\partial^2 \hat V}{\partial\phi_1\partial\phi_2}\right)\\
    &=& u_1^2\left(-\frac{\partial \hat V}{\partial T}+\frac{\phi_1^2}{2}\frac{\partial^2 \hat V}{\partial\phi_1^2}\right) + u_2^2\left(-\frac{\partial \hat V}{\partial T}+\frac{\phi_2^2}{2}\frac{\partial^2 \hat V}{\partial\phi_2^2}\right) \\
    &&+ u_3^2\left(-\frac{\partial \hat V}{\partial T} + \frac{1}{2}\phi_1^2\frac{\partial^2 \hat V}{\partial\phi_1^2}+\frac{1}{2}\phi_2^2 \frac{\partial^2 \hat V}{\partial\phi_2^2}
    +\phi_1\phi_2\frac{\partial^2 \hat V}{\partial\phi_1\partial\phi_2}\right)\leq  0. 
\end{eqnarray*}
The above properties are derived in the region $1\leq \phi_2\leq \phi_1$, but they readily extend to the whole quadrant where $\phi_1,\phi_2>0$ as shown in the following result.

\begin{proposition}\label{properties}
    The function $\hat V$ is in $C([0,T_0]\times (0,\infty)^2)\cap C^{1,2}((0,T_0]\times (0,\infty)^2)$ with bounded derivatives 
    $\frac{\partial \hat V}{\partial \phi_1}$ and $\frac{\partial \hat V}{\partial \phi_2}$,
    and it satisfies
    \begin{equation}\label{eq1}
    -\frac{\partial \hat V}{\partial T}+\frac{1}{2}\phi_1^2\frac{\partial^2 \hat V}{\partial\phi_1^2}\leq 0,
    \end{equation}
    \begin{equation}\label{eq2}
    -\frac{\partial \hat V}{\partial T}+\frac{1}{2}\phi_2^2\frac{\partial^2 \hat V}{\partial\phi_2^2}\leq 0
    \end{equation}
    and
    \begin{equation}\label{eq3}
    -\frac{\partial \hat V}{\partial T}+\frac{1}{2}\phi_1^2\frac{\partial^2 \hat V}{\partial\phi_1^2}+\frac{1}{2}\phi_2^2\frac{\partial^2 \hat V}{\partial\phi_2^2}+\phi_1\phi_2\frac{\partial^2 \hat V}{\partial\phi_1\partial\phi_2}\leq 0.
    \end{equation}
Also, 
\begin{itemize} 
\item[(i)]
\eqref{eq1} and \eqref{eq2} hold with equality in the region where $\min\{\phi_1,\phi_2\}\geq 1$;
\item [(ii)]
\eqref{eq1} and \eqref{eq3} hold with equality in the region where $\min\{\phi_1,1\}\geq \phi_2$;
\item [(iii)]
\eqref{eq2} and \eqref{eq3} hold with equality in the region where $\min\{\phi_2,1\}\geq \phi_1$.
\end{itemize}   
\end{proposition}

\begin{proof}
The claimed regularity of $\hat V$ on the extended domain $(0,T_0)\times(0,\infty)^2$ follows by verifying that the respective derivatives agree along all six interfaces between the regions of piecewise definition. We illustrate the argument along the interface where $1=\phi_2\leq\phi_1$. 
By the definition in \eqref{eq:def_v_full}, we have
\[\hat V(T,\phi_1,\phi_2)= \phi_2\hat V\left(T,\frac{\phi_1}{\phi_2},\frac{1}{\phi_2}\right)\]
for $\phi_2< 1\leq \phi_1$.
In this region, we thus find that $\hat V$ satisfies 
\[    \frac{\partial \hat V}{\partial \phi_1}(T,\phi_1,\phi_2)=\hat V_1\left(T,\frac{\phi_1}{\phi_2},\frac{1}{\phi_2}\right),\]
where, to avoid notational confusion through the extension of $\hat V$, we denote in this proof 
\[  \hat V_1\left(T,\frac{\phi_1}{\phi_2},\frac{1}{\phi_2}\right):=\frac{\partial \hat V}{\partial x}(T,x,y)\bigg\vert_{x=\frac{\phi_1}{\phi_2},y=\frac{1}{\phi_2}}\]
the partial derivative of the candidate value function $\hat V$ with respect to its first spatial coordinate on the triangle $1\leq x_2\leq x_1$. Using similar notations $\hat V_2$, $\hat V_{11}$, $\hat V_{22}$ and $\hat V_{12}$ for the other partial derivatives, we obtain
\[    \frac{\partial \hat V}{\partial \phi_2}(T,\phi_1,\phi_2)=\hat V\left(T,\frac{\phi_1}{\phi_2},\frac{1}{\phi_2}\right)-\frac{\phi_1}{\phi_2}\hat V_1\left(T,\frac{\phi_1}{\phi_2},\frac{1}{\phi_2}\right)-\frac{1}{\phi_2}\hat V_2\left(T,\frac{\phi_1}{\phi_2},\frac{1}{\phi_2}\right),\]
\[    \frac{\partial^2 \hat V}{\partial\phi_1^2}(T,\phi_1,\phi_2)=\frac{1}{\phi_2}\hat V_{11}\left(T,\frac{\phi_1}{\phi_2},\frac{1}{\phi_2}\right),\]
\[    \frac{\partial^2 \hat V}{\partial\phi_2^2}(T,\phi_1,\phi_2)=\frac{\phi_1^2}{\phi_2^3}\hat V_{11}\left(T,\frac{\phi_1}{\phi_2},\frac{1}{\phi_2}\right)+\frac{1}{\phi_2^3}\hat V_{22}\left(T,\frac{\phi_1}{\phi_2},\frac{1}{\phi_2}\right)+\frac{2\phi_1}{\phi_2^3}\hat V_{12}\left(T,\frac{\phi_1}{\phi_2},\frac{1}{\phi_2}\right),\]
\[\frac{\partial^2 \hat V}{\partial\phi_1\partial\phi_2}(T,\phi_1,\phi_2)=\frac{-\phi_1}{\phi_2^2}\hat V_{11}\left(T,\frac{\phi_1}{\phi_2},\frac{1}{\phi_2}\right)-\frac{1}{\phi_2^2}\hat V_{12}\left(T,\frac{\phi_1}{\phi_2},\frac{1}{\phi_2}\right)\] 
and
\[ \frac{\partial \hat V}{\partial T}(T,\phi_1,\phi_2) =\phi_2\frac{\partial \hat V}{\partial T}\left(T,\frac{\phi_1}{\phi_2},\frac{1}{\phi_2}\right).\]
A direct inspection shows that these derivatives are continuous and coincide with the derivatives given in Lemma \ref{derivatives} when $\phi_2=1$. 

Moreover, the inequalities \eqref{eq1}--\eqref{eq3} hold in the region with $\phi_2<1\leq \phi_1$. More specifically, 
\begin{align}
    -\frac{\partial \hat V}{\partial T}(T,\phi_1,\phi_2)+\frac{\phi_2^2}{2} \frac{\partial^2 \hat V}{\partial\phi_2^2}(T,\phi_1,\phi_2)
    &=\frac{\phi_2}{2\sqrt{T}}\varphi\left(\frac{-\ln\frac{\phi_1}{\phi_2^2}+\frac{T}{2}}{\sqrt{T}}\right)-\frac{\phi_1}{2\sqrt{T}}\varphi\left(\frac{\ln\phi_1+\frac{T}{2}}{\sqrt{T}}\right)\\
    &=\frac{1}{2\sqrt{T}}\varphi\left(\frac{-\ln\phi_1+\frac{T}{2}}{\sqrt{T}}\right)\left(e^{\frac{2\ln\phi_2(\ln\phi_1-\ln\phi_2)}{T}}-1\right)< 0, 
\end{align}
whereas \eqref{eq1} and \eqref{eq3} hold as equalities, cf. property (ii). The remaining regions of the first quadrant can be treated similarly; we omit the details. Using Lemma \ref{lem:derivative_bound}, one can also verify that the bounds on $\frac{\partial \hat V}{\phi_1}$ and $\frac{\partial \hat V}{\phi_2}
$ hold inside the remaining regions of the domain. 

It remains to show that $\hat V$ is continuous at $(0,\phi)$ for every $\phi=(\phi_1,\phi_2)\in (0,\infty)^2$. Let $(T^{(n)},\phi^{(n)})\rightarrow(0,\phi)$. For $T>0$ we have that $|\partial_{\phi_i}\hat V|\leq 1$ and hence
\[|\hat V(T,\phi^{(n)})-\hat V(T,\phi)|\leq|\phi^{(n)}_{1}-\phi_1|+|\phi^{(n)}_{2}-\phi_2|,\]
which proves the statement since $|\hat V(T^{(n)},\phi)-\hat V(0,\phi)|\rightarrow 0$ for every $\phi\in(0,\infty)^2$.
\end{proof}

\begin{theorem}\label{verification}
 The function $V$ defined in \eqref{eq:value_function} satisfies $V\equiv \hat V$. Moreover, both FTL and FTRU are optimal controls in the sense that 
    \[V(T,\phi_1,\phi_2)=\mathbb E^{\mathbb Q^u}[\max\{\Phi^u_1(T),\Phi^u_2(T),1\}]  \]
    if $u$ is given by FTL or FTRU.
\end{theorem}

\begin{proof}
Given any control $u\in\mathcal U$ and any $0<\varepsilon<T$, Itô's formula applied to the process $t\mapsto \hat V(T-t, \Phi_1^u(t),\Phi_2^u(t))$ yields
\begin{align}\label{supermg} 
\notag \hat V(\varepsilon,\Phi_1^u(T-\varepsilon),\Phi_2^u(T-\varepsilon)) &= \hat V(T,\phi_1,\phi_2)+
    \int_0^{T-\varepsilon} \left(\mathcal A^u\hat V-\frac{\partial \hat V}{\partial T}\right)(T-t, \Phi_1^u(t),\Phi_2^u(t))\,dt\\
& \hspace{4mm}   + M^u(T-\varepsilon),
    \end{align}
where 
\begin{equation}
\mathcal A^u \hat V=\frac{1}{2}(u_1^2(t)+u_3^2(t))(\Phi^u_1(t))^2\frac{\partial^2 \hat V}{\partial\phi_1^2} +
\frac{1}{2}(u_2^2(t)+u_3^2(t))(\Phi^u_2(t))^2\frac{\partial^2 \hat V}{\partial\phi_2^2}+u_3^2(t)\Phi_1^u(t)\Phi_2^u(t)\frac{\partial^2 \hat V}{\partial\phi_1\partial\phi_2}
\end{equation}
and 
\begin{eqnarray*}
M^u(T-\varepsilon) &=& \int_0^{T-\varepsilon} \Phi_1^u(t)\frac{\partial\hat V}{\partial\phi_1}(T-t,\Phi^u_1(t),\Phi_2^u(t)) \left(u_1(t)\,d W_1^u(t)-u_3(t)\,dW_3^u(t)\right) \\
&& + \int_0^{T-\varepsilon} 
\Phi_2^u(t)\frac{\partial\hat V}{\partial\phi_2}(T-t,\Phi^u_1(t),\Phi_2^u(t))\left(u_2(t)\,dW_2^u(t)-u_3(t)\,dW_3^u(t)\right).
\end{eqnarray*}
Since $\E^{\mathbb Q^u}[\left(\Phi_i^u(t)\right)^2]\leq \phi_i^2 e^t$ and $\bigl\vert\frac{\partial \hat V}{\partial\phi_i}\bigr\vert\leq 1$ in all domains, $M^u(T)$ is a square-integrable $\mathbb Q^u$-martingale. Moreover, since \mbox{$u_1^2(t)+u_2^2(t)+u_3^2(t)=1$}, it follows from Proposition~\ref{properties} that 
\begin{align}
\label{ineqver}
\notag\mathcal A^u\hat V-\frac{\partial \hat V}{\partial T} &= u_1^2(t)\left(-\frac{\partial \hat V}{\partial T} + \frac{1}{2}(\Phi^u_1(t))^2\frac{\partial^2 \hat V}{\partial\phi_1^2}\right) +u_2^2(t)\left(-\frac{\partial \hat V}{\partial T} + \frac{1}{2}(\Phi^u_2(t))^2\frac{\partial^2 \hat V}{\partial\phi_2^2}\right)\\
\notag 
&\quad +u_3^2(t)\left(-\frac{\partial \hat V}{\partial T} + \frac{1}{2}(\Phi^u_1(t))^2\frac{\partial^2 \hat V}{\partial\phi_1^2} + 
\frac{1}{2}(\Phi^u_2(t))^2\frac{\partial^2 \hat V}{\partial\phi_2^2}+\Phi_1^u(t)\Phi_2^u(t)\frac{\partial^2 \hat V}{\partial\phi_1\partial\phi_2}\right)\\
&\leq  0,
\end{align}
so 
taking the expectation on both sides of \eqref{supermg} yields 
\[\mathbb E^{\mathbb Q^u}[\hat V(\varepsilon,\Phi_1^u(T-\varepsilon),\Phi_2^u(T-\varepsilon))]\leq \hat V(T,\phi_1,\phi_2).\]
Note that $\hat V(T,\phi_1,\phi_2)\leq 1+ \phi_1+\phi_2$, and thus 
\[\hat V(\varepsilon,\Phi_1^u(T-\varepsilon),\Phi_2^u(T-\varepsilon))\leq 1+\sup_{0\leq t\leq T}\Phi_1^u(t)+\sup_{0\leq t\leq T}\Phi_2^u(t)=:Y.\]
By the Jensen and Doob maximal inequalities, we obtain
\[\E^{\mathbb Q^u}[\sup_{0\leq t\leq T} \Phi_i^u(t)]\leq\left(\E^{\mathbb Q^u}\left[\sup_{0\leq t\leq T} (\Phi_i^u(t))^2\right]\right)^{\frac{1}{2}}\leq\left(4\E^{\mathbb Q^u}[(\Phi_i^u(T))^2]\right)^{\frac{1}{2}},\]
so $Y$ is integrable as the second moment of $\Phi_i^u(T)$ is bound from above. Now, since $\Phi_i^u$ has continuous paths and $\hat V\in C([0,T_0]\times (0,\infty)^2)$ by Proposition \ref{properties}, dominated convergence gives
\begin{align}
    \mathbb E^{\mathbb Q^u}[\max\{\Phi^u_1(T),\Phi^u_2(T),1\}]&=\mathbb E^{\mathbb Q^u}[\lim_{\varepsilon \rightarrow 0}\hat V(\varepsilon,\Phi_1^u(T-\varepsilon),\Phi_2^u(T-\varepsilon))]\\&=\lim_{\varepsilon \rightarrow 0}\mathbb E^{\mathbb Q^u}[\hat V(\varepsilon,\Phi_1^u(T-\varepsilon),\Phi_2^u(T-\varepsilon))]\leq \hat V(T,\phi_1,\phi_2).
    \end{align}
Since $u\in\mathcal U$ was arbitrary, this implies that 
\[V(T,\phi_1,\phi_2)\leq \hat V(T,\phi_1,\phi_2).\]

On the other hand, choosing $u$ corresponding to FTL or FTRU we have equality in \eqref{ineqver}, so we also have $V(T,\phi_1,\phi_2)\geq \hat V(T,\phi_1,\phi_2)$. This finishes the proof.
\end{proof}

\begin{rem}
    In view of properties (i)-(iii) of Proposition~\ref{properties}, it follows from the proof above that any control $u\in\mathcal U$ that spends no time on the trailing coordinate, i.e. $u_i(t)=0$ whenever $\Pi_i(t)<\min_{j\neq i}\Pi_j(t)$, is optimal.
\end{rem}

\begin{cor}
    For the uniform distribution $\phi_1=\phi_2=1$, we have 
    \[V(T,1,1)=3N\left(\frac{\sqrt{T}}{2}\right) -e^{-T/9}N\left(\frac{\sqrt{T}}{6}\right).\]
\end{cor}

\section{Other strategies}

We have seen in Theorem~\ref{verification} above that both FTL and FTRU are optimal strategies. Implementing them requires continuous monitoring of the processes and adaptation of the controls, so it is natural to ask whether there exist simpler strategies with a similar value. To address this question, the current section offers a short digression from the main theme and studies a few alternative, suboptimal strategies.

\subsection{Following-the-Initial-Leader}\label{sec:static_str}
We first consider the non-dynamic strategies where one statically observes the $i$th coordinate, so $u_i(t)\equiv 1$ and $u_j(t)\equiv 0$ for $j\not= i$ and all $t\geq0$.
In the case $i=1$, we thus have $u\equiv(1,0,0)$ at all times, and we define the value of this strategy by
\begin{equation}\label{U1}
V_1(T,\phi_1,\phi_2):= 
\mathbb E^{\mathbb Q^u}\left[\max\{\Phi^u_1(T),\phi_2,1\}\right],
\end{equation}where 
\[d\Phi^u_1(t) = \Phi^u_1(t)\,d W^u_1(t) \]
and $\Phi_1^u(0)=\phi_1$,
cf. \eqref{eq:phi_dynamics} and \eqref{eq:value_function}. 
Note that the expected value in \eqref{U1}
resembles the one appearing in the pricing of a call option in the standard Black-Scholes setting (\cite{BlackS}), and using similar calculations we find that
\begin{equation}\label{eq:V1}
V_1(T,\phi_1,\phi_2)=
\phi_1 N\left(\frac{\ln\frac{\phi_1}{\max\{\phi_2,1\}}+\frac{T}{2}}{\sqrt{T}}\right)+\max\{\phi_2,1\} N
\left(\frac{\ln\frac{\max\{\phi_2,1\}}{\phi_1}+\frac{T}{2}}{\sqrt{T}}\right).
\end{equation}

Similarly, the value functions corresponding to the static strategies $u\equiv (0,1,0)$ and $u\equiv (0,0,1)$ are given by 
\[V_2(T,\phi_1,\phi_2)=
\phi_2 N\left(\frac{\ln\frac{\phi_2}{\max\{\phi_1,1\}}+\frac{T}{2}}{\sqrt{T}}\right)+\max\{\phi_1,1\} N
\left(\frac{\ln\frac{\max\{\phi_1,1\}}{\phi_2}+\frac{T}{2}}{\sqrt{T}}\right)\]
and 
\[V_3(T,\phi_1,\phi_2)=
N\left(\frac{-\ln\max\{\phi_1,\phi_2\}+\frac{T}{2}}{\sqrt{T}}\right)
+\max\{\phi_1,\phi_2\}N\left(\frac{\ln\max\{\phi_1,\phi_2\}+\frac{T}{2}}{\sqrt{T}}\right),\]
respectively. 

It is easy to check that $V_1\geq \max\{V_2,V_3\}$ on the region  $\phi_1\geq \max\{\phi_2,1\}$. Similarly, we find on all other regions that the value is largest if one follows the coordinate with the highest initial rank.
We thus define 
\[V^{FTIL}(T,\phi_1,\phi_2):=\max_{1\leq i\leq3}V_i(T,\phi_1,\phi_2),\]
and refer to $V^{FTIL}$ as the value of the strategy {\em Following-the-Initial-Leader} (FTIL).  

\begin{rem}
The strategy FTIL will {\bfseries not} give an arbitrarily good precision as the observation time $T$ tends to infinity. In fact, on the triangle $1\leq\phi_2\leq\phi_1$ the formula in \eqref{eq:V1} gives
\[
\frac{1}{1+\phi_1+\phi_2} V^{FTIL}(T,\phi_1,\phi_2)\leq  \frac{\phi_1 + \phi_2}{1+\phi_1+\phi_2}=\pi_1+\pi_2.
\]
Also, it is straightforward to check that any precision in the interval $(0,\pi_1+\pi_2)$ can be achieved if $T$ is chosen large enough.

The restriction on the precision for FTIL can be explained intuitively as follows. 
If the chosen first coordinate is in fact the drifting one, then this will be detected (if $T$ is sufficiently large), and this happens with probability $\pi_1$.
On the other hand, with probability $1-\pi_1$, the first coordinate is {\em not} the drifting one. In this case, one eventually knows (again,
if $T$ is large) that the drifting coordinate is either the second one or the third one, with asymptotic conditional probabilities $\pi_2/(\pi_2+\pi_3)$ and $\pi_3/(\pi_2+\pi_3)$, respectively.
The precision is therefore bounded by $\pi_1+(1-\pi_1)\frac{\pi_2}{\pi_2+\pi_3}=\pi_1+\pi_2$.
\end{rem}

\subsection{Following-the-Loser}\label{sec:loser}

\begin{figure}[!h]
\centering
\begin{minipage}{0.49\textwidth}
    \centering
    \includegraphics[width=\textwidth]{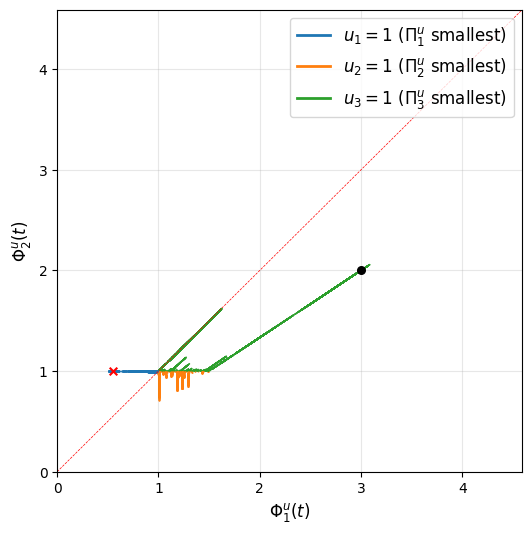}
\end{minipage}
\begin{minipage}{0.49\textwidth}
    \centering
    \includegraphics[width=\textwidth]{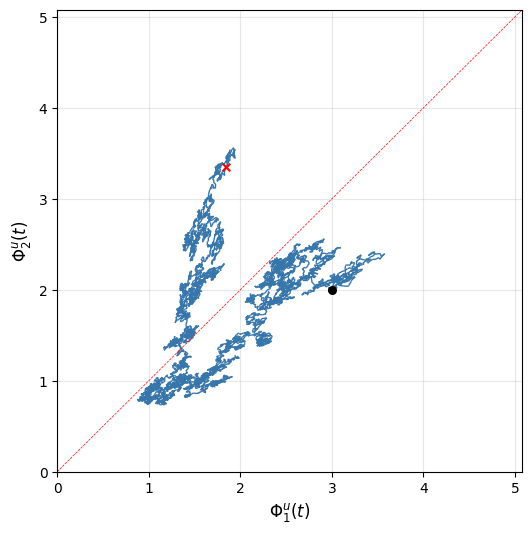}
\end{minipage}
\caption{Trajectories of the two dimensional process $(\Phi_1^u,\Phi^u_2)$ for the Follow-the-Loser (left) and Follow-Them-All (right). The state of the process is highlighted by a dot for $t=0$, and by a cross for $t=T$.}
\label{fig:trajectories_extra}
\end{figure}

We next perform a short study on the remaining single-rank strategy {\em Following-the-Loser} (FTLo) in which the smallest coordinate is followed at all times, i.e. $(f_1,f_2,f_3)\equiv(0,0,1)$. As we argue below, this is the worst possible strategy. 
The dynamics under the FTLo strategy $u$ are such that 
\[R_1^u(t)=\Phi_I^u(t),\qquad \text{where}\qquad I:=\mathrm{argmax}_{j}\phi_j\] 
for all $t<\tau:=\inf\{t\geq0:R_1^u(t)=R_2^u(t)=R_3^u(t)=1\}$, so the process with the initially leading coordinate remains the largest until the uniform point is reached (see Figure \ref{fig:trajectories_extra}). Also, similar but opposite to FTL, we have $R_1^u(t)\equiv R_2^u(t)$ for all $t\geq\tau$, and the index of the leading coordinate can only change at times where all ranks are equal to $1$.
For an illustration of the process $(\Phi_1^u,\Phi_2^u)$, see Figure~\ref{fig:trajectories_extra}.

Heuristic arguments, parallel to the ones in Section~\ref{sec:candidate}, lead to the PDE problem
\begin{equation}\label{PDE_FTLo}
\left\{\begin{array}{ll}
\frac{\partial \hat V}{\partial T}=\frac{1}{2}\phi_1^2\frac{\partial^2 \hat V}{\partial\phi_1^2}+ \frac{1}{2}\phi_2^2\frac{\partial^2 \hat V}{\partial\phi_2^2}+\phi_1\phi_2\frac{\partial^2 \hat V}{\partial\phi_1\partial\phi_2} & 1\leq \phi_2\leq \phi_1\\
\hat V(0,\phi_1,\phi_2)=\phi_1 & 1\leq \phi_2\leq \phi_1\\
\frac{\phi_1}{2}\frac{\partial \hat V}{\partial \phi_1}+\frac{\partial \hat V}{\partial \phi_2}=\frac{1}{2}\hat V & 1=\phi_2<\phi_1\\
\frac{\partial \hat V}{\partial \phi_1} + \frac{\partial \hat V}{\partial \phi_2} =\frac{2}{3}\hat V & 1=\phi_2=\phi_1
\end{array}\right.
\end{equation}
for the value on the infinite triangle $1\leq\phi_2\leq \phi_1$.

The solution to \eqref{PDE_FTLo} can be constructed using a Brownian motion
$Z(t)=-\frac{t}{2}+W(t)$ and $\underline Z(t)=\inf_{0\leq s\leq t}Z(s)$ as in Section~\ref{sec:candidate}. To do that, let
the auxiliary process $S_1$ be defined by 
\[S_1(t)=\left\{\begin{array}{ll}
\phi_1 \exp\left\{Z(t)\right\} & 0\leq t<\tau_1\\
\phi_1\exp\left\{Z(t) -\frac{1}{2}(\ln\phi_2+\underline Z(t))\right\} & \tau_1\leq t<\tau_2\\
\exp\left\{Z(t) -\underline Z(t)\right\} & t\geq \tau_2,
\end{array}\right.\]
where
\[\tau_1:=\inf\{t\geq 0:Z(t)\leq -\ln\phi_2\}\]
and 
\[\tau_2:= \inf\{t\geq 0:Z(t)\leq \ln\frac{\phi_2}{\phi_1^2}\}.\]
We then let
\[U_1:=\E\left[S_1(T)1_{\{\underline Z(T)\geq -\ln \phi_2\}}\right]
=\phi_1 N\left(\frac{\ln \phi_2+\frac{T}{2}}{\sqrt{T}}\right)-\frac{\phi_1}{\phi_2}N\left(\frac{-\ln \phi_2+\frac{T}{2}}{\sqrt{T}}\right),\]
\begin{align}
U_2 &:=\E\left[e^{\frac{1}{2}(\ln\phi_2+\underline Z(t)) }S_1(T)1_{\{\ln\frac{\phi_2}{\phi_1^2}\leq\underline Z(T)< -\ln \phi_2\}}\right]\\
&=\frac{\phi_1}{\phi_2}N\left(\frac{-\ln \phi_2+\frac{T}{2}}{\sqrt{T}}\right)-\frac{\phi_2}{\phi_1}N\left(\frac{\ln \frac{\phi_2}{\phi_1^2}+\frac{T}{2}}{\sqrt{T}}\right)+\phi_1N\left(\frac{-\ln \phi_2-\frac{T}{2}}{\sqrt{T}}\right)-\phi_1N\left(\frac{\ln \frac{\phi_2}{\phi_1^2}-\frac{T}{2}}{\sqrt{T}}\right)
\end{align}
and 
\begin{align}
    U_3 &:=\E\left[e^{\frac{1}{2}(\ln\phi_2+ \ln\frac{\phi_2}{\phi_1^2})-\frac{2}{3}(\ln\frac{\phi_2}{\phi_1^2}-\underline Z(t)) }  S_1(T)1_{\{\underline Z(T)\leq \ln\frac{\phi_2}{\phi_1^2}\}}\right]\\
        &=\frac{3\phi_2}{2\phi_1}N\left(\frac{\ln \frac{\phi_2}{\phi_1^2}+\frac{T}{2}}{\sqrt{T}}\right)+\frac{(\phi_1\phi_2)^{1/3}}{2}e^{-T/9}N\left(\frac{\ln\frac{\phi_2}{\phi_1^2}-\frac{T}{6}}{\sqrt T}\right),
\end{align}
and we define 
\begin{align}
V^{FTLo}(T,\phi_1,\phi_2) &:= U_1+U_2+U_3\\
&= \phi_1 N\left(\frac{\ln\frac{\phi_1^2}{\phi_2}+\frac{T}{2}}{\sqrt T}\right) +\frac{\phi_2}{2\phi_1} N\left(\frac{\ln\frac{\phi_2}{\phi_1^2}+\frac{T}{2}}{\sqrt T}\right)\\
&\hspace{4mm}+\frac{(\phi_1\phi_2)^{1/3}}{2}e^{-T/9}N\left(\frac{\ln\frac{\phi_2}{\phi_1^2}-\frac{T}{6}}{\sqrt T}\right).
\end{align}

As in Section \ref{sec:ver}, we can calculate all required derivatives and find for $1\leq\phi_2\leq\phi_1$ that 
\[-\frac{\partial V^{FTLo}}{\partial T}+\frac{\phi_1^2}{2}\frac{\partial^2 V^{FTLo}}{\partial\phi_1^2}=\frac{\phi_2}{2\phi_1}N\left(\frac{\ln\frac{\phi_2}{\phi_1^2}+\frac{T}{2}}{\sqrt T}\right)+\frac{\phi_1}{\sqrt{T}}\varphi\left(\frac{\ln\frac{\phi_1^2}{\phi_2}+\frac{T}{2}}{\sqrt T}\right)\geq0,\]
\[-\frac{\partial V^{FTLo}}{\partial T}+\frac{\phi_2^2}{2}\frac{\partial^2 V^{FTLo}}{\partial\phi_2^2}=0\]
and 
\begin{equation}
    -\frac{\partial V^{FTLo}}{\partial T}+\frac{1}{2}\phi_1^2\frac{\partial^2  V^{FTLo}}{\partial\phi_1^2}+\frac{1}{2}\phi_2^2\frac{\partial^2  V^{FTLo}}{\partial\phi_2^2}+\phi_1\phi_2\frac{\partial^2 V^{FTLo}}{\partial\phi_1\partial\phi_2}= 0.
\end{equation}
We extend the value function in the spirit of \eqref{hom} to $(0,T]\times(0,\infty)^2$ by setting
\[V^{FTLo}(T,\phi_1,\phi_2):=\min\{1,\phi_1,\phi_2\} V^{FTLo}\left(T,\frac{\max\{1,\phi_1,\phi_2\}}{\min\{1,\phi_1,\phi_2\}}, \frac{\mathrm{mid}\{1,\phi_1,\phi_2\}}{\min\{1,\phi_1,\phi_2\}}\right).\]
It turns out that $V^{FTLo}$ is then continuous, but not everywhere $C^1$. In fact,  
\begin{align}\label{eq:ftlo_extended}
    \left(\left.\frac{\partial V^{FTLo}_+}{\partial \phi_1}-\frac{\partial V^{FTLo}_-}{\partial \phi_1}\right)\right\vert_{\phi_1=\phi_2}&=\left.\left(\frac{\partial V^{FTLo}_+}{\partial \phi_1}-\frac{\partial V^{FTLo}_+}{\partial \phi_2}\right)\right\vert_{\phi_1=\phi_2} \\&= 
N\left(\frac{\ln\phi_1+\frac{T}{2}}{\sqrt T}\right)
-\frac{1}{\phi_1}N\left(\frac{-\ln\phi_1+\frac{T}{2}}{\sqrt T}\right)>0
\end{align}
for $\phi_1=\phi_2>1$, where $V^{FTLo}_+$ denotes the value function in the region $1\leq\phi_2\leq\phi_1$, and $V^{FTLo}_-$ the value function in $1\leq\phi_1<\phi_2$. 
This implies that $V^{FTLo}$ 
exhibits a positive kink along the diagonal $\{\phi_1=\phi_2\}$ for $\phi_1>1$. Similarly, one finds a positive kink along the axes $\{\phi_1=1\}$ for $\phi_2<1$, and $\{\phi_2=1\}$ for $\phi_1<1$, so verification requires a generalized version of Itô's formula (cf. \cite[Thm. 2.1, Rem. 2.2]{Peskir_ito}). Crucially, all the correction terms along the non-smooth boundaries have a non-negative sign, and for FTLo the diffusion is along the kink. Also note that at the uniform point we have
\[\left(\frac{\partial V^{FTLo}}{\partial \phi_1}-\frac{\partial V^{FTLo}}{\partial \phi_2}\right)(T,1,1)=0,\]
so the critical non-smooth boundaries do not intersect, and hence Itô's formula from \cite{Peskir_ito} applies.
Therefore, similar arguments as in Theorem \ref{verification} can be used to
show that FTLo is the worst possible control in \eqref{eq:orginal_problem}. 

\begin{rem}
Follow-the-Loser will also not give arbitrarily good precision as $T$ tends to infinity. In fact, on $1\leq\phi_2\leq\phi_1$ we have
\[\frac{1}{1+\phi_1+\phi_2}V^{FTLo}(T,\phi_1,\phi_2)\leq \pi_3 \left(\phi_1+\frac{\phi_2}{2\phi_1}\right)=\pi_1+\frac{\pi_3}{2}\frac{\pi_2}{\pi_1},\]
and one may check that any precision smaller than $\pi_1+\frac{\pi_3}{2}\frac{\pi_2}{\pi_1}$ can be obtained for large enough $T$. 

\end{rem}

\subsection{Follow-Them-All}\label{sec:followall}

As a last digression, we consider the strategy $u\equiv (\frac{1}{\sqrt 3}, \frac{1}{\sqrt 3} ,\frac{1}{\sqrt 3})$, i.e. the strategy where the control variable is divided uniformly between the three coordinates. We call this strategy the {\em Follow-Them-All} (FTA) strategy.
In this case one seeks the expected value 
\begin{equation}\label{FTA}
V^{FTA}(T,\phi_1,\phi_2):=\E^{\mathbb Q^u}\left[\max\{\Phi_1^u(T),\Phi_2^u(T),1\}\right]
\end{equation}
where 
\[\Phi_i^u(T)=\phi_i e^{-\frac{T}{3}+\frac{1}{\sqrt 3} W^u_i(T)-\frac{1}{\sqrt 3} W^u_3(T)} \qquad \quad i=1,2.\]
For an illustration of the process $(\Phi_1^u,\Phi_2^u)$, see Figure~\ref{fig:trajectories_extra}.

Similar to Section \ref{sec:static_str}, 
the expected value in \eqref{FTA} resembles the one appearing in pricing of options on the maximum of two assets, cf. \cite{STULZ}.
In fact, the expected value in \eqref{FTA} becomes
\[\E^{\mathbb Q^u}\left[\max\{\Phi_1^u(T),\Phi_2^u(T),1\}\right]=\phi_1N_2\left(q_{13},q_{12},\frac{1}{2}\right)+\phi_2N_2\left(q_{23},q_{21},\frac{1}{2}\right)+N_2\left(q_{31},q_{32},\frac{1}{2}\right),\]
where
\begin{equation}
    q_{ij}=\frac{\ln\frac{\phi_i}{\phi_j}+\frac{T}{3}}{\sqrt{\frac{2T}{3}}},\qquad\qquad i,j\in\{1,2,3\}, 
\end{equation}
and 
\[N_2(\alpha,\beta,\rho)=\int_{-\infty}^\alpha\int_{-\infty}^\beta\frac{1}{2\pi\sqrt{1-\rho^2}}\exp\left(-\frac{x^2-2\rho x y + y^2}{2(1-\rho^2)}\right)\,dx\,dy\] denotes the cumulative distribution function of a standard bivariate normal distribution with correlation coefficient $\rho$. Moreover, recall that $\phi_3=1$.

\begin{figure}[!h]
\centering
\begin{minipage}{0.49\textwidth}
    \centering
    \includegraphics[width=\textwidth]{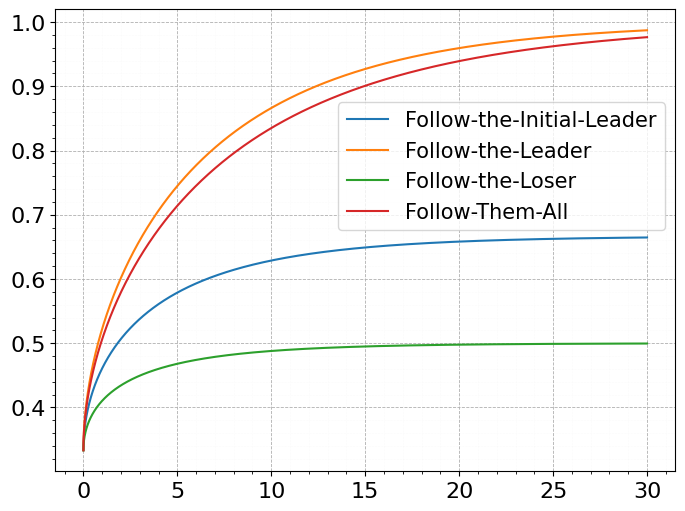}
\end{minipage}
\begin{minipage}{0.49\textwidth}
    \centering
    \includegraphics[width=\textwidth]{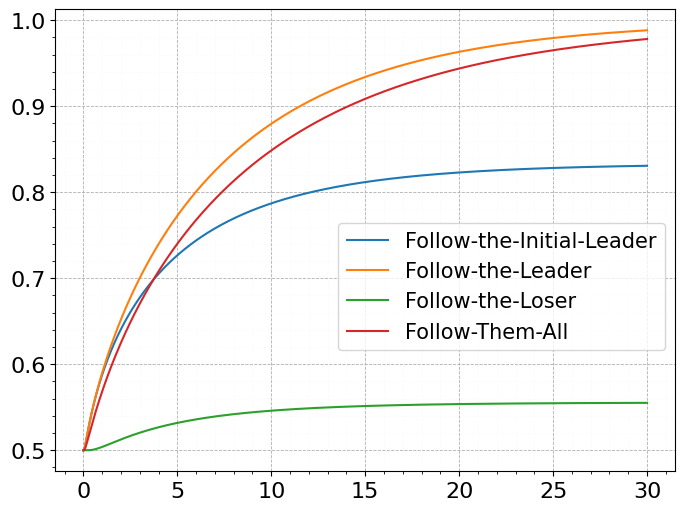}
\end{minipage}
\caption{The value function $P(T,\pi_1,\pi_2,\pi_3)=\frac{1}{1+\phi_1+\phi_2}V(T,\phi_1,\phi_2)$ for FTL and the corresponding values for FTIL and FTLo for a uniform prior (left) and the prior $(\pi_1,\pi_2,\pi_3)=(1/2,1/3,1/6)$ (right).}
\label{fig:valueftions}
\end{figure} 

We end this section with a short comparison of the different (sub-)optimal strategies. In Figure~\ref{fig:valueftions}, we illustrate how the value functions corresponding to the strategies FTL, FTIL, FTLo, and FTA depend on $T$ for two different priors. 
Note in particular that the FTA strategy is the only suboptimal strategy presented here that achieves an arbitrarily high precision. Moreover, as can be seen in the right figure, FTIL
is preferred over FTA for small $T> 0$ and $\pi_1>\pi_2$, as under FTIL the actual leader is observed with full speed in the beginning.

To complement Figure~\ref{fig:valueftions}, in Table~\ref{table:precision} we present the fixed time $T$ required for the value functions, under the strategies FTL, FTIL, FTLo, and FTA, to attain given precision thresholds under the uniform prior. 

\begin{table}
    \centering
    \begin{tabular}{|c| c c c c c|}
        \hline
        \diagbox[dir=SE]{\small{strategy}}{\small{precision}} & 0.5 & 0.67 & 0.9 & 0.95 & 0.99 \\ [0.5ex] 
        \hline
        FTL & 0.781 & 3.127 & 12.381 & 18.209 & 32.187 \\ [1ex] 
        \hline
        FTIL & 1.820 & $\infty$ & -- & -- & -- \\ [1ex]
        \hline
        FTLo & $\infty$ & -- & -- & -- & -- \\ [1ex]
          \hline
        FTA & 0.929 & 3.735 & 14.917 & 22.024 & 39.201 \\ [0.5ex] \hline   
    \end{tabular}
    \caption{For the uniform prior $(\phi_1,\phi_2,\phi_1)=(1,1,1)$, values of $T$ that are required to attain expected precisions $0.5$, $2/3\approx 0.67$, $0.9$, $0.95$, and $0.99$
    under strategies FTL, FTA, FTIL, and FTLo. By $T=\infty$ we denote that the particular precision is the (unattainable) supremum of the value function.
    }
    \label{table:precision}
\end{table}

\section{The scanning problem in higher dimensions}

In the main body of the article, we have studied the 3-dimensional scanning problem. In this final section, we extend our analysis to the scanning problem in $n$ dimensions, with $n\geq 3$. For brevity, we omit some calculations and other details as they are entirely parallel to the 3-dimensional case.
In fact, when deriving the value function, similar reasoning as in Sections~\ref{sec:filtering}--\ref{sec:candidate} above applies, and we can determine the value function explicitly.

More specifically, starting from an $n$-dimensional $\mathbb F$-Brownian motion $X$, let $\mathcal U$ be the collection of $n$-dimensional $\mathbb F$-progressively measurable processes $u(t)=(u_1(t),\ldots,u_n(t))$ with $0\leq u_i(\cdot)\leq 1$ for $i\in\{1,\ldots,n\}$ and $\sum_{i=1}^n u_i^2=1$. 
Following the set-up in Sections~\ref{sec:setup}--\ref{sec:filtering}, we define posterior probability ratio processes $(\Phi^u_1,...,\Phi^u_{n-1})$ with 
\[d\Phi^u_k(t) = \Phi^u_k(t)\left(u_k(t)\,d W^u_k(t) - u_n(t)\,d W^u_n(t)\right),\]
where $W^u$ is an $n$-dimensional Brownian motion under a measure $\mathbb Q^u$. In the $n$-dimensional scanning problem, we are interested in the quantities
\begin{equation}\label{V^n}
V^n(T,\phi_1,...,\phi_{n-1}):=\sup_{u\in\mathcal U}\mathbb E^{\mathbb Q^u}[\max\{\Phi^u_1(T),...,\Phi^u_{n-1}(T),1\}]
\end{equation}
and
\[
P^{n}(T,\pi_1,\ldots,\pi_n) = \pi_nV^{n}(T,\phi_1,...,\phi_{n-1}).
\]

In this set-up, rank-based strategies are defined analogously to before, and, in particular, Follow-the-Leader is the strategy in which the coordinate with the highest rank is observed with full speed at any time, corresponding to specification $f=(1,0,0...,0)$. Similarly, Follow-the-Runner-Up corresponds to specification $f=(0,1,0,...,0)$.

To derive a candidate value 
$\hat V:=\hat V^{n}(T,\phi_1,...,\phi_{n-1})$ for the FTL strategy, using similar arguments as before, we find on the (infinite) cone $1=:\phi_n\leq \phi_{n-1}\leq...\leq\phi_1$ that $\hat V$ should satisfy
\begin{equation}\label{PDE_ndim}
\left\{\begin{array}{ll}
\frac{\partial \hat V}{\partial T}= \frac{1}{2}\phi_1^2 \frac{\partial^2 \hat V}{\partial\phi_1^2} & 1\leq \phi_{n-1}\leq...\leq \phi_1\\
\hat V=\phi_1 & T=0\\
(k-1)\frac{\partial \hat V}{\partial \phi_1} =\frac{\partial \hat V}{\partial \phi_2} +...+\frac{\partial \hat V}{\partial \phi_k}& \phi_1=...=\phi_k>\phi_{k+1}\geq 1, k\in\{2,...,n-1\}\\
\frac{\partial \hat V}{\partial \phi_1}(T,\phi_1,\ldots,\phi_{n-1})=\frac{1}{n}\hat V & \phi_1=...=\phi_{n-1}=1.\end{array}\right.\end{equation}

The candidate value $\hat V$ is then constructed explicitly
using an auxiliary process $(S_1,...,S_{n-1})$ for which the first coordinate diffuses and is perturbed from below. More precisely, let 
\[Z(t)=-\frac{t}{2}+ W(t)\quad \&\quad
\underline Z(t)=\inf_{0\leq s\leq t}Z(s)\] 
as in \eqref{Z}--\eqref{uZ}. 
The process $S_1$ is given by
\[S_1(t)=\left\{\begin{array}{ll}
(\phi_1...\phi_k)^{1/k}\exp\left\{Z(t)-\frac{k-1}{k}\underline Z(t)\right\} & \tau_{k}\leq t<\tau_{k+1}, \,k=1,...,n-1 \\
\exp\left\{Z(t)-\underline Z(t)\right\} & \tau_{n}<t<\infty,
\end{array}\right.\]
and $S_k$ is given by
\[S_k(t)=\left\{\begin{array}{ll}
\phi_k & 0\leq t<\tau_k\\
(\phi_1...\phi_l)^{1/l}\exp\left\{\frac{1}{l}\underline Z(t)\right\} & \tau_{k}\leq t<\tau_{n}, \,l=k,...,n-1 \\
1 & \tau_{n}<t<\infty,
\end{array}\right.\]
where $\tau_1=0$
and
\begin{eqnarray*}
\tau_k &=& \inf\{t\geq 0:S_1(t)=\phi_k\}\\
&=&\inf\left\{t\geq 0:Z(t)\leq \ln\frac{\phi_{k}^{k-1}}{\phi_1...\phi_{k-1}}\right\}
\end{eqnarray*}
for $k=2,...,n$.

Let 
\[y_k=\left\{\begin{array}{cl}
0 & k=1\\
\ln\frac{\phi_k^{k-1}}{\phi_1...\phi_{k-1}} & 2\leq k\leq n
\end{array}\right.\]
and define
\begin{equation}\label{dkekfk}
    e_k = \frac{y_k+\frac{T}{2}}{\sqrt{T}}, \quad f_k = \frac{y_k+(\frac{1}{2}-\frac{1}{k})T}{\sqrt T}, \quad g_k = \frac{y_{k+1}+(\frac{1}{2}-\frac{1}{k})T}{\sqrt T}.
\end{equation}
After some simplifications, we can relate the identities $d_1,\ldots,d_4$ defined in 
Section~\ref{sec:candidate} to those defined in~\eqref{dkekfk} as follows:
\begin{align*}
    d_1=-g_1,&&d_2=e_2,&&d_3=e_3,&&d_4=f_3.
\end{align*}

Calculations similar to those in Section~\ref{sec:candidate} yield
\begin{align}\label{Uk}
\hat U_k(T,\phi_1,...,\phi_{n-1}) &:=
\E\left[S_1(T) 1_{\{\tau_k\leq T<\tau_{k+1}\}}\right]\\
&\hspace{-20mm}= k\phi_k N\left(e_k\right)
-k\phi_{k+1} N \left(e_{k+1}\right) +(2-k)(\phi_1...\phi_k)^{\frac{1}{k}}e^{\frac{1-k}{2k^2}T}\left(N\left(f_k\right)
- N \left(g_k\right)\right)
\end{align}
for $k=1,...,n-1$, and 
\begin{align}
\label{Un}
\hat U_n(T,\phi_1,...,\phi_{n-1}) &:=
\E\left[e^{-\frac{1}{n}(\ln \phi_1\ldots\phi_{n-1}-\underline Z(T))}S_1(T) 1_{\{\tau_n\leq T\}}\right]\\
&= n N\left(e_n\right)+(2-n)(\phi_1...\phi_{n-1})^{\frac{1}{n}}e^{\frac{1-n}{2n^2}T}N\left(f_n\right).
\end{align}
Also, setting $y_{n+1}:=-\infty$, we note that formula \eqref{Un} can be written in the form \eqref{Uk}, and thus the candidate value function on the cone $1\leq\phi_{n-1}\leq\ldots\leq\phi_1$ becomes
\begin{align} \label{Vn}
\hat V(T,\phi_1,...,\phi_{n-1}) &= \sum_{k=1}^n\hat U_k(T,\phi_1,...,\phi_{n-1})\\
&=\sum_{k=1}^{n}\phi_k N\left(e_k\right)
 +\sum_{k=1}^n(2-k)(\phi_1...\phi_k)^{\frac{1}{k}}
e^{\frac{1-k}{2k^2}T}\left(N \left(f_k\right) 
-N \left(g_k\right)\right).
\end{align}
Note that for dimension $n=3$ the function above coincides with $\hat V$ from Section~\ref{sec:candidate}. 

To show that the value $\hat V(T,\phi_1,...,\phi_{n-1})$ is optimal, we use the following result.

\begin{lem}\label{lem:n-dim_operators}
    For $\hat V(T,\phi_1,\ldots,\phi_{n-1})$ as given in~\eqref{Vn}, we have 
    \begin{equation}\label{eq:direction 1}
        -\frac{\partial \hat V}{\partial T}+\frac{1}{2}\phi_1^2\frac{\partial^2 \hat V}{\partial \phi_1^2}=0
    \end{equation}
    and
    \begin{equation}\label{eq:direction 2}
    -\frac{\partial \hat V}{\partial T}+\frac{1}{2}\phi_2^2\frac{\partial^2 \hat V}{\partial \phi_2^2}=0
    \end{equation}
    for $T>0$.
    Moreover,
    \begin{align}\label{eq:direction k}
    -\frac{\partial \hat V}{\partial T}+\frac{1}{2}\phi_i^2\frac{\partial^2 \hat V}{\partial \phi_i^2} 
    &=
    \frac{1}{\sqrt{T}}\left(\frac{i-2}{i-1}\phi_i\varphi(e_i)
    -\sum_{k=2}^{i-1}\frac{\phi_k \varphi(e_k)}{k(k-1)}\right)\\
    &\hspace{4mm} -\sum_{k=2}^{i-1}(\phi_1\cdots\phi_k)^{\frac{1}{k}}\frac{(k-1)(k-2)}{2k^2}e^{\frac{(1-k)T}{2k^2}}\left(N\left(f_k\right) -N \left(g_k\right)\right)
    \\
    &\leq 0
    \end{align}
    for $i=3,...,n-1$,
    and 
    \begin{align}\label{eq:direction n}
    -\frac{\partial \hat V}{\partial T}+\frac{1}{2}\sum_{i,j=1}^{n-1}\phi_i\phi_j\frac{\partial^2 \hat V}{\partial \phi_i\partial \phi_j}&=
    \frac{1}{\sqrt{T}}\left(\frac{n-2}{n-1}\phi_n\varphi(e_n)-\sum_{k=2}^{n-1}\frac{\phi_k\varphi(e_k)}{k(k-1)}\right)
    \\
    &\hspace{4mm}
    -\sum_{k=2}^{n-1}(\phi_1\cdots\phi_k)^{\frac{1}{k}}\frac{(k-1)(k-2)}{2k^2}e^{\frac{(1-k)T}{2k^2}}\left(N\left(f_k\right) -N \left(g_k\right)\right)
    \\
    &\leq 0.
    \end{align}
\end{lem}
\begin{proof}
By direct differentiation (and lengthy calculations), one obtains
    \begin{equation}\label{eq:n-dim_tderivative}
        \frac{\partial \hat V}{\partial T} = \sum_{k=3}^{n}\frac{(k-1)(k-2)}{2k^2}(\phi_1\cdots\phi_k)^{\frac{1}{k}}e^{\frac{1-k}{2k^2}T}(N(f_k)-N(g_k))+\frac{1}{\sqrt T} \sum_{k=2}^{n}\frac{\phi_k\varphi(e_k)}{k(k-1)}.
    \end{equation}
    Similarly, for $i=1,...,n-1$ one obtains
\begin{equation}\label{eq:n-dim_1stderivative}
        \frac{\partial \hat V}{\partial \phi_i} = N(e_i)+\frac{1}{\phi_i}\sum_{k=i}^{n}\frac{2-k}{k}(\phi_1\cdots\phi_k)^{\frac{1}{k}}e^{\frac{1-k}{2k^2}T}(N(f_k)-N(g_k)).
    \end{equation}
    Differentiating~\eqref{eq:n-dim_1stderivative} yields
    \begin{align}\label{eq:n-dim_2ndderivative}
        \phi_i^2\frac{\partial^2 \hat V}{\partial \phi_i^2} = &\frac{2}{\sqrt T}\left(\frac{(i-1)\phi_i\varphi(e_i)}{i}+\sum_{k=i+1}^{n}\frac{\phi_k\varphi(e_k)}{k(k-1)}\right)\\
        &+\sum_{k=i}^n\frac{(k-1)(k-2)}{k^2}(\phi_1\cdots\phi_k)^{\frac{1}{k}}e^{\frac{1-k}{2k^2}T}(N(f_k)-N(g_k))
    \end{align}
    and, for $i<j$,
   \begin{align}\label{eq:n-mixed derivative}
        \phi_i\phi_j\frac{\partial^2 \hat V}{\partial \phi_i\partial\phi_j} = 
        &\frac{2}{\sqrt T}\left(\frac{-\phi_j\varphi(e_j)}{j}+\sum_{k=j+1}^{n}\frac{\phi_k\varphi(e_k)}{k(k-1)}\right)\\
        &+\sum_{k=j}^n\frac{(2-k)}{k^2}(\phi_1\cdots\phi_k)^{\frac{1}{k}}e^{\frac{1-k}{2k^2}T}(N(f_k)-N(g_k)).
    \end{align}
    Combining equations~\eqref{eq:n-dim_tderivative} and~\eqref{eq:n-dim_2ndderivative}--\eqref{eq:n-mixed derivative} yields \eqref{eq:direction 1},
    \eqref{eq:direction 2} and the equalities in \eqref{eq:direction k} and \eqref{eq:direction n}. 
    
    To prove the inequalities in~\eqref{eq:direction k}--\eqref{eq:direction n}, 
    first note that
    \begin{equation}\label{eq:n-dim_ineq-1stterm}
        \frac{1}{\sqrt{T}}\left(\frac{i-2}{i-1}\phi_i\varphi(e_i)-\sum_{k=2}^{i-1}\frac{\phi_k \varphi(e_k)}{k(k-1)}\right)=\frac{1}{\sqrt T}\sum_{k=2}^{i-1}\frac{k-1}{k}(\phi_{k+1}\varphi(e_{k+1})-\phi_{k}\varphi(e_{k}))
    \end{equation}
    for $i=3,...,n$, so the equality in \eqref{eq:direction k} can be written
\begin{align}\label{eq:sum}
    &-\frac{\partial \hat V}{\partial T}+\frac{1}{2}\phi_i^2\frac{\partial^2 \hat V}{\partial \phi_i^2} \\
    &=
    \sum_{k=2}^{i-1}\frac{k-1}{k}\left(\frac{\phi_{k+1}\varphi(e_{k+1})-\phi_{k}\varphi(e_{k})}{\sqrt{T}}
 -(\phi_1\cdots\phi_k)^{\frac{1}{k}}\frac{(k-2)}{2k}e^{\frac{(1-k)T}{2k^2}}\left(N\left(f_k\right) -N \left(g_k\right)\right)\right)
   \end{align} 
   (and a similar expression for the equality in \eqref{eq:direction n}).
   We will show that every term on the RHS of \eqref{eq:sum} is non-positive. Indeed, the term with index $k$ is non-positive if 
 \begin{equation}\label{eq:eq}
    \phi_{k+1}\varphi(e_{k+1})= \phi_{k}\varphi(e_{k}).
    \end{equation}
   On the other hand, fix $k\in\{2,...,i-1\}$ and assume that
    \begin{equation}\label{eq:noteq}
    \phi_{k+1}\varphi(e_{k+1})\not= \phi_{k}\varphi(e_{k}).
    \end{equation}
Using the parametrization $x(t)=(1-t)f_k+tg_k$ with $t\in[0,1]$, so that $x(0)=f_k$ and $x(1)=g_k$, log-concavity of $\varphi(\cdot)$ gives
    \begin{align}\label{eq:n-dim_lognorm}
        N(f_k)-N(g_k)&=\int_{g_k}^{f_k}\varphi(x)dx=(f_k-g_k)\int_0^1\varphi(x(t))dt\\
        &\geq(f_k-g_k)\int_0^1\varphi(f_k)^{1-t}\varphi(g_k)^t dt,
    \end{align}
 so
    \begin{align}\label{eq:n-dim_cdfbound}
        (\phi_1\cdots\phi_k)^{\frac{1}{k}}e^{\frac{1-k}{2k^2}T}(N(f_k)-N(g_k))&\geq (\phi_1\cdots\phi_k)^{\frac{1}{k}}e^{\frac{1-k}{2k^2}T}(f_k-g_k)\int_0^1\varphi(f_k)^{1-t}\varphi(g_k)^t dt\\
        &= (f_k-g_k)\int_0^1(\phi_{k}\varphi(e_{k}))^{1-t}(\phi_{k+1}\varphi(e_{k+1}))^t dt\\
        &= (f_k-g_k)\phi_{k}\varphi(e_{k})\int_0^1 \left(\frac{\phi_{k+1}\varphi(e_{k+1})}{\phi_{k}\varphi(e_{k}) } \right)^t dt\\
        &= (f_k-g_k)\frac{\phi_{k+1}\varphi(e_{k+1})-\phi_{k}\varphi(e_{k})}{\ln (\phi_{k+1}\varphi(e_{k+1}))-\ln (\phi_{k}\varphi(e_{k}))},
    \end{align}
  where we used the identities 
    \begin{equation}\label{eq:n-dim_Gkidendities}
        (\phi_1\cdots\phi_k)^{\frac{1}{k}}e^{\frac{1-k}{2k^2}T}\varphi(f_k)=\phi_k\varphi(e_k) \quad \& \quad (\phi_1\cdots\phi_k)^{\frac{1}{k}}e^{\frac{1-k}{2k^2}T}\varphi(g_k) = \phi_{k+1}\varphi(e_{k+1}).
    \end{equation}
    We note that
    \begin{equation}\label{eq:n-dim_fkgkdiff}
        f_k-g_k=\frac{k(\ln\phi_k-\ln\phi_{k+1})}{\sqrt T},
    \end{equation}
so 
\begin{align}
 &  \frac{\phi_{k+1}\varphi(e_{k+1})-\phi_{k}\varphi(e_{k})}{\sqrt{T}}
 -(\phi_1\cdots\phi_k)^{\frac{1}{k}}\frac{(k-2)}{2k}e^{\frac{(1-k)T}{2k^2}}\left(N\left(f_k\right) -N \left(g_k\right)\right)\\
 &\hspace{4mm}\leq\frac{1}{\sqrt T} \frac{\phi_{k+1}\varphi(e_{k+1})-\phi_{k}\varphi(e_{k})}{\ln (\phi_{k+1}\varphi(e_{k+1}))-\ln (\phi_{k}\varphi(e_{k}))}\\
        &\hspace{8mm}\times\bigg(\ln (\phi_{k+1}\varphi(e_{k+1}))-\ln (\phi_{k}\varphi(e_{k}))
        - \frac{k-2}{2}(\ln\phi_k-\ln\phi_{k+1})\bigg).
\end{align}

  Now,
  \begin{align}\label{eq:n-dimfinalbound}
         \ln (\phi_{k+1}\varphi(e_{k+1}))-\ln (\phi_{k}\varphi(e_{k}))
        - \frac{k-2}{2}(\ln\phi_k-\ln\phi_{k+1})
        =-\frac{y^2_{k+1}-y^2_k}{2T} \leq 0,
    \end{align}
and it follows that all terms in the sum on the RHS of \eqref{eq:sum} are non-positive.    
\end{proof}

As in the 3-dimensional case, to proceed with the verification we extend the definition of $\hat V$ to the full domain $[0,T_0]\times(0,\infty)^{n-1}$ as follows. Let
\[\max_{j\in\{1,\ldots,n\}}\phi_j=:\phi_{(1)}\geq\phi_{(2)}\geq\ldots\geq\phi_{(n)}:=\min_{j\in\{1,\ldots,n\}}\phi_j\] 
denote the descending order statistic of the starting values, and define $\hat V$  similarly to \eqref{eq:def_v_full} by
\begin{equation}\label{eq:extension_ndim}
\hat V(T,\phi_1,\ldots\phi_{n-1}):=\phi_{(n)}\hat V\left(T,\frac{\phi_{(1)}}{\phi_{(n)}},\frac{\phi_{(2)}}{\phi_{(n)}},\ldots,\frac{\phi_{(n-1)}}{\phi_{(n)}}\right),    
\end{equation}
where the RHS is the function defined in \eqref{Vn}. As in Section \ref{sec:ver}, one can verify that this extension is twice continuously differentiable. Moreover, as in Proposition~\ref{properties}, the inequality 
\begin{equation}\label{ver1}
-\frac{\partial \hat V}{\partial T}+\frac{1}{2}\phi_k^2\frac{\partial^2 \hat V}{\partial \phi_k^2} 
\leq 0
\end{equation}
holds for any $k=1,2,...,n-1$ in the entire domain, as well as 
\begin{equation}\label{ver2}
-\frac{\partial \hat V}{\partial T}+\frac{1}{2}\sum_{i,j=1}^{n-1}\phi_i\phi_j\frac{\partial^2 \hat V}{\partial \phi_i\partial \phi_j}\leq 0.
\end{equation}
Furthermore, if $\phi_k\in\{\phi_{(1)},\phi_{(2)}\}$ so that 
$\phi_k$ is one of the two largest coordinates, then 
\begin{equation}\label{ver3}
-\frac{\partial \hat V}{\partial T}+\frac{1}{2}\phi_k^2\frac{\partial^2 \hat V}{\partial \phi_k^2}
=0
\end{equation}
if $k\in\{1,...,n-1\}$, and 
\begin{equation}\label{ver4}
-\frac{\partial \hat V}{\partial T}+\frac{1}{2}\sum_{i,j=1}^{n-1}\phi_i\phi_j\frac{\partial^2 \hat V}{\partial \phi_i\partial \phi_j}= 0
\end{equation}
if $k=n$.
It is now straightforward to perform a verification procedure similar to the one in Section~\ref{sec:ver}, based on \eqref{ver1}, \eqref{ver2},
\eqref{ver3} and \eqref{ver4}. We omit the details, and simply state the result.

\begin{theorem}\label{thm:ndim}
Let $n\in \mathbb N$, $n\geq 3$, be the dimension of the scanning problem. Then the value in \eqref{V^n} is given by $V^n(T,\phi_1,...,\phi_{n-1})=\hat V(T,\phi_1,...,\phi_{n-1})$, where $\hat V$ is given in \eqref{eq:extension_ndim}.
Moreover, both FTL and FTRU are optimal controls in the sense that 
\[V^{n}(T,\phi_1,...,\phi_{n-1})=\mathbb E^{\mathbb Q^u}[\max\{\Phi^u_1(T),...,\Phi^u_{n-1}(T),1\}]\] 
if $u$ is given by FTL or FTRU.
\end{theorem}

\begin{rem}\label{rem:ndimmono}
For the uniform prior, the value of the $n$-dimensional scanning problem is given by 
\begin{equation}\label{Vnunif}
P^{n}(T):= P^{n}\left(T,\frac{1}{n},\ldots,\frac{1}{n}\right)= N\left(\frac{\sqrt{T}}{2}\right)- 
\left(1-\frac{2}{n}\right)e^{\frac{1-n}{2n^2}T}N\left( \frac{(n-2)\sqrt{T}}{2n} \right).
\end{equation}
Then $P^n$ decreases with the dimension $n$ since it follows from \eqref{Vnunif} that
    \[
    \left(P^n-P^{n+1}\right)(T) = \left(1-\frac{2}{n+1}\right)e^{\frac{-n}{2(n+1)^2}T}N\left(  \frac{(n-1)\sqrt{T}}{2(n+1)}\right) - \left(1-\frac{2}{n}\right)e^{\frac{1-n}{2n^2}T}N\left(  \frac{(n-2)\sqrt{T}}{2n}\right),    \]
    and it is straightforward to check that 
    \[1-\frac{2}{n+1}\geq 1-\frac{2}{n}\quad \&\quad \frac{-n}{2(n+1)^2}\geq \frac{1-n}{2n^2} \quad \& \quad \frac{n-1}{2(n+1)}\geq \frac{n-2}{2n}\]
    for $n\geq 3$.  
    Notably, however, it follows from the representation \eqref{Un} that the expression for the value function $V^n(T):=V^n(T,1,\ldots,1)=nP^{n}(T)$ is increasing in $n$ since the factor in front of the killing rate decreases.
\end{rem}

\begin{figure}[!h]
\centering
\begin{minipage}{0.49\textwidth}
    \centering
    \includegraphics[width=\textwidth]{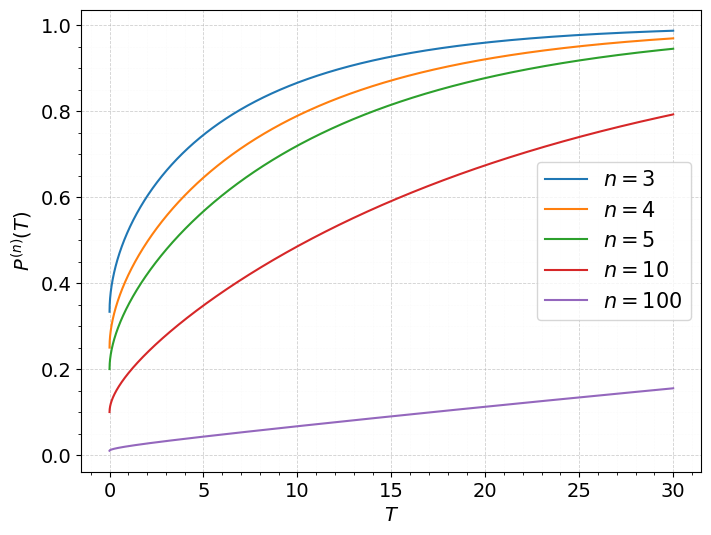}
\end{minipage}
\begin{minipage}{0.49\textwidth}
    \centering
    \includegraphics[width=\textwidth]{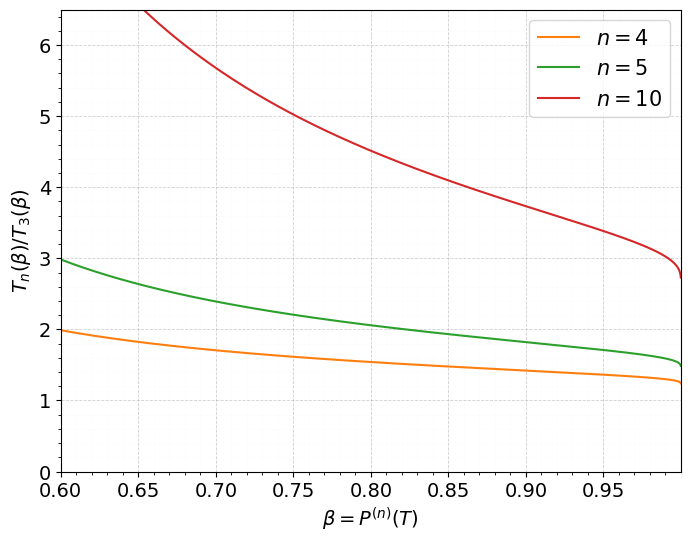}
\end{minipage}
\caption{Value functions $P^{n}(T)$, for fixed $n=3,4,5,10,100$, that are calculated with uniform priors $\pi_i=1/n$ for all $i=1,\ldots,n$ (left). On the right, quotients $T^n(\beta)/T^3(\beta)$ are plotted for a few values of $n$.
}
\label{fig:value_ndim}
\end{figure}

In Table~\ref{table:ndim_precision}, times $T^n(\beta)$ are provided, where $T^n(\beta)$ is the time required to reach in expectation a certain precision $\beta\in(\frac{1}{n},1)$ in dimension $n$. In Figure~\ref{fig:value_ndim} we plot $P^n$ under the uniform prior for different dimensions $n$. We also plot quotients $\frac{T^n(\beta)}{T^3(\beta)}$ for a few values of $n$.
The numerics indicate that this quotient is monotone decreasing in $\beta$, with a limit that is below $n/3$. 

\begin{table}
    \centering
    \begin{tabular}{|c|c c c c c|}
    \hline
    \diagbox[dir=SE]{\small{$\quad n$}}{\small{precision}}& 0.5 & 0.67 & 0.9 & 0.95 & 0.99 \\ [0.5ex] 
    \hline
    $n=3$ & 0.781 & 3.127 & 12.381 & 18.209 & 32.187 \\ [1ex] 
    \hline
    $n=4$ & 2.065 & 5.568 & 17.586 & 24.814 & 41.820 \\ [1ex] 
    \hline
    $n=5$ & 3.458 & 7.966 & 22.544 & 31.136 & 51.197 \\ [1ex]
    \hline
    $n=10$ & 10.618 & 19.506 & 46.212 & 61.614 & 97.378 \\ [1ex]
    \hline
    $n=100$ & 135.948 & 217.861 & 461.087 & 601.117 & 926.256 \\ [0.5ex]
    \hline
    \end{tabular}
    \caption{For the uniform prior $(\phi_1,\ldots,\phi_n)=(1,\ldots,1)$, values of $T$ that are required to attain precisions $0.5$, $2/3\approx0.67$, $0.9$, $0.95$, and $0.99$ in the $n$-dimensional scanning problem for $n=3,4,5,10,100$. Note that the row with $n=3$ is identical to the FTL row in Table~\ref{table:precision}.
    }
    \label{table:ndim_precision}
\end{table}

\begin{ai}
   The code for the figures was partially written with the help of AI. AI was also used to assist with the proof of Lemma 4.3 and in Lemma 8.1 to check calculations of the derivatives. All AI-assisted content was reviewed and verified by the authors, who take full responsibility for the content of this paper.
\end{ai}

\bibliographystyle{amsplain}
\bibliography{FTL} 

@article {bayraktar2013,
    AUTHOR = {Bayraktar, Erhan and Kravitz, Ross},
     TITLE = {Quickest search over {B}rownian channels},
   JOURNAL = {Stochastics},
  FJOURNAL = {Stochastics. An International Journal of Probability and
              Stochastic Processes},
    VOLUME = {86},
      YEAR = {2014},
    NUMBER = {3},
     PAGES = {473--490}}

@article {BlackS,
    AUTHOR = {Black, Fischer and Scholes, Myron},
     TITLE = {The pricing of options and corporate liabilities},
   JOURNAL = {J. Polit. Econ.},
  FJOURNAL = {Journal of Political Economy},
    VOLUME = {81},
      YEAR = {1973},
    NUMBER = {3},
     PAGES = {637--654}
}

@book {BS,
    AUTHOR = {Borodin, Andrei N. and Salminen, Paavo},
     TITLE = {Handbook of {B}rownian motion---facts and formulae},
    SERIES = {Probability and its Applications},
   EDITION = {Second},
 PUBLISHER = {Birkh\"{a}user Verlag, Basel},
      YEAR = {2002},
     PAGES = {xvi+672}
}

@article {DS,
    AUTHOR = {Dalang, Robert C. and Shiryaev, Albert N.},
     TITLE = {A quickest detection problem with an observation cost},
   JOURNAL = {Ann. Appl. Probab.},
  FJOURNAL = {The Annals of Applied Probability},
    VOLUME = {25},
      YEAR = {2015},
    NUMBER = {3},
     PAGES = {1475--1512},
      ISSN = {1050-5164}
}

@incollection {D,
    AUTHOR = {Doney, R. A.},
     TITLE = {Some calculations for perturbed {B}rownian motion},
 BOOKTITLE = {S\'{e}minaire de {P}robabilit\'{e}s, {XXXII}},
    SERIES = {Lecture Notes in Math.},
    VOLUME = {1686},
     PAGES = {231--236},
 PUBLISHER = {Springer, Berlin},
      YEAR = {1998},
      ISBN = {3-540-64376-1},
   MRCLASS = {60J65 (60J55)},
  MRNUMBER = {1655296},
       DOI = {10.1007/BFb0101760},
       URL = {https://doi.org/10.1007/BFb0101760},
}

@article {EKMT,
    AUTHOR = {Ekstr\"{o}m, Erik and Kitapbayev, Yerkin and Milazzo, Alessandro and Tolonen-Weckstr\"{o}m, Topias},
     TITLE = {An Irreversible Investment Problem with a Learning-by-Doing Feature},
   JOURNAL = {Math. Oper. Res.},
  FJOURNAL = {Mathematics of Operations Research},
    VOLUME = {},
      YEAR = {2026},
    NUMBER = {},
     PAGES = {}
}

@article {EMO,
    AUTHOR = {Ekstr\"{o}m, Erik and Milazzo, Alessandro and Olofsson,
              Marcus},
     TITLE = {The de {F}inetti problem with uncertain competition},
   JOURNAL = {SIAM J. Control Optim.},
  FJOURNAL = {SIAM Journal on Control and Optimization},
    VOLUME = {61},
      YEAR = {2023},
    NUMBER = {5},
     PAGES = {2997--3017}
}

@article {EPZ,
    AUTHOR = {Ernst, P. A. and Peskir, G. and Zhou, Q.},
     TITLE = {Optimal real-time detection of a drifting {B}rownian
              coordinate},
   JOURNAL = {Ann. Appl. Probab.},
  FJOURNAL = {The Annals of Applied Probability},
    VOLUME = {30},
      YEAR = {2020},
    NUMBER = {3},
     PAGES = {1032--1065},
      ISSN = {1050-5164}}

@article {ERZ,
    AUTHOR = {Ernst, Philip A. and Rogers, L. C. G. and Zhou, Quan},
     TITLE = {When is it best to follow the leader?},
   JOURNAL = {Stochastic Process. Appl.},
  FJOURNAL = {Stochastic Processes and their Applications},
    VOLUME = {130},
      YEAR = {2020},
    NUMBER = {6},
     PAGES = {3394--3407},
      ISSN = {0304-4149}
}

@article {IK,
    AUTHOR = {Ichiba, Tomoyuki and Karatzas, Ioannis},
     TITLE = {Degenerate competing three-particle systems},
   JOURNAL = {Bernoulli},
  FJOURNAL = {Bernoulli. Official Journal of the Bernoulli Society for
              Mathematical Statistics and Probability},
    VOLUME = {28},
      YEAR = {2022},
    NUMBER = {3},
     PAGES = {2067--2094}
}

@article {K,
    AUTHOR = {Klein, Manuel},
     TITLE = {Comment on ``{I}nvestment timing under incomplete
              information''},
   JOURNAL = {Math. Oper. Res.},
  FJOURNAL = {Mathematics of Operations Research},
    VOLUME = {34},
      YEAR = {2009},
    NUMBER = {1},
     PAGES = {249--254},
      ISSN = {0364-765X,1526-5471},
}

@article {KY,
    AUTHOR = {Klimko, E. M. and Yackel, James},
     TITLE = {Optimal search strategies for {W}iener processes},
   JOURNAL = {Stochastic Process. Appl.},
  FJOURNAL = {Stochastic Processes and their Applications},
    VOLUME = {3},
      YEAR = {1975},
     PAGES = {19--33}
}

@article {PR,
    AUTHOR = {Posner, E. and Rumsey, H.},
TITLE = {Continuous sequential decision in the presence of a finite number of hypotheses}, 
JOURNAL = {IEEE Trans. Inform. Theory},
VOLUME = {12},
YEAR = {1966},
NUMBER = {2},
PAGES = {248--255}
}

@book {RY,
    AUTHOR = {Revuz, Daniel and Yor, Marc},
     TITLE = {Continuous martingales and {B}rownian motion},
    SERIES = {Grundlehren der mathematischen Wissenschaften [Fundamental
              Principles of Mathematical Sciences]},
    VOLUME = {293},
   EDITION = {Third},
 PUBLISHER = {Springer-Verlag, Berlin},
      YEAR = {1999},
     PAGES = {xiv+602}
}

@article {Ke2019,
    AUTHOR = {Ke, T. Tony and Villas-Boas, J. Miguel},
     TITLE = {Optimal learning before choice},
   JOURNAL = {J. Econom. Theory},
  FJOURNAL = {Journal of Economic Theory},
    VOLUME = {180},
      YEAR = {2019},
     PAGES = {383--437},
      ISSN = {0022-0531,1095-7235},
   MRCLASS = {91B06},
}

@article {Karatzas84,
    AUTHOR = {Karatzas, Ioannis},
     TITLE = {Gittins indices in the dynamic allocation problem for
              diffusion processes},
   JOURNAL = {Ann. Probab.},
  FJOURNAL = {The Annals of Probability},
    VOLUME = {12},
      YEAR = {1984},
    NUMBER = {1},
     PAGES = {173--192},
      ISSN = {0091-1798,2168-894X},
   MRCLASS = {90C40 (62L05 90D15 93E05)}
}

@article {PW,
    AUTHOR = {Perman, Mihael and Werner, Wendelin},
     TITLE = {Perturbed {B}rownian motions},
   JOURNAL = {Probab. Theory Related Fields},
  FJOURNAL = {Probability Theory and Related Fields},
    VOLUME = {108},
      YEAR = {1997},
    NUMBER = {3},
     PAGES = {357--383}
}

@book {shiry,
    AUTHOR = {Shiryaev, A. N.},
     TITLE = {Optimal stopping rules},
    SERIES = {Stochastic Modelling and Applied Probability},
    VOLUME = {8},
      NOTE = {Translated from the 1976 Russian second edition by A. B. Aries,
              Reprint of the 1978 translation},
 PUBLISHER = {Springer-Verlag, Berlin},
      YEAR = {2008},
     PAGES = {xii+217}
}

@article{ZS,
    author = {Zhitlukhin, Mikhail V. and Shiryaev, Albert N.},
    title = {A {B}ayesian sequential testing problem of three hypotheses for {B}rownian motion},
    journal = {Statistics and Risk Modeling},
    volume = {28},
    pages = {227--249},
    year = {2011}, 
    DOI = {10.1524/stnd.2011.1109}
}

@article {Z,
    AUTHOR = {Zigangirov, K. \v{S}.},
     TITLE = {On a problem of optimal scanning},
   JOURNAL = {Teor. Verojatnost. i Primenen.},
  FJOURNAL = {Akademija Nauk SSSR. Teorija Verojatnoste\u{\i} i ee
              Primenenija},
    VOLUME = {11},
      YEAR = {1966},
     PAGES = {333--338}
}

@article{STULZ,
author = {R. M. Stulz},
title = {Options on the minimum or the maximum of two risky assets: Analysis and applications},
journal = {Journal of Financial Economics},
volume = {10},
number = {2},
pages = {161-185},
year = {1982},
}

@article {prokaj,
    AUTHOR = {Prokaj, Vilmos},
     TITLE = {The solution of the perturbed {T}anaka-equation is pathwise
              unique},
   JOURNAL = {Ann. Probab.},
  FJOURNAL = {The Annals of Probability},
    VOLUME = {41},
      YEAR = {2013},
    NUMBER = {3B},
     PAGES = {2376--2400},
}

@phdthesis{murtinu,
    author = {Murtinu, Marco},
    title = {Stochastic optimal control for problems arising in data science},
    school = {University of Bath},
    year = {2023},
    url = {https://researchportal.bath.ac.uk/en/studentTheses/stochastic-optimal-control-for-problems-arising-in-data-science/}
}

@article{zigangirov,
author = {Zigangirov, K. \v{S}.},
title = {On a Problem in Optimal Scanning},
journal = {Theory of Probability \& Its Applications},
volume = {11},
number = {2},
pages = {294-298},
year = {1966},
doi = {10.1137/1111025},
URL = { 
        https://doi.org/10.1137/1111025
},
eprint = { 
        https://doi.org/10.1137/1111025
}
}

@incollection {Peskir_ito,
    AUTHOR = {Peskir, Goran},
     TITLE = {A change-of-variable formula with local time on surfaces},
 BOOKTITLE = {S\'eminaire de {P}robabilit\'es {XL}},
    SERIES = {Lecture Notes in Math.},
    VOLUME = {1899},
     PAGES = {69--96},
 PUBLISHER = {Springer, Berlin},
      YEAR = {2007},
}

@InProceedings{GK-BAI,
  title = 	 {Optimal Best Arm Identification with Fixed Confidence},
  author = 	 {Garivier, Aurélien and Kaufmann, Emilie},
  pages = 	 {998--1027},
  year = 	 {2016},
  series = 	 {29th Annual Conference on Learning Theory},
  month = 	 {23--26 Jun},
  publisher =    {PMLR},
}

@inproceedings{ABM-BAI,
author = {Audibert, Jean-Yves and Bubeck, Sébastien and Munos, Remi},
year = {2010},
month = {27--29 Jun},
pages = {41-53},
title = {Best Arm Identification in Multi-Armed Bandits},
journal = {23rd Annual Conference on Learning Theory},
series = {23rd Annual Conference on Learning Theory},
publisher = {JMLR W\&CP}
}
	
\end{document}